\documentclass[12pt, twoside, reqno]{amsart}

\usepackage{soul}
\usepackage{blindtext}
\usepackage{amssymb}
\usepackage{amsmath}
\usepackage{mathtools}
\usepackage{amsaddr}

\usepackage{centernot}
\usepackage{etoolbox}
\usepackage{enumitem}
\setlist[enumerate]{label=(\alph*)}
\usepackage[lmargin=1in, rmargin=1in, tmargin=1.25in, bmargin=1.25in]{geometry}
\usepackage{booktabs}
\usepackage{lmodern}
\usepackage[T1]{fontenc}
\usepackage[final, tracking=true, kerning=true, spacing=true, factor=1100, stretch=10, shrink=10]{microtype}
\microtypecontext{spacing=nonfrench}
\usepackage[dvipsnames,svgnames,x11names]{xcolor}
\usepackage[colorlinks=true, citecolor=Blue3, linkcolor=Blue3, urlcolor=violet]{hyperref}
\usepackage{bookmark}
\usepackage[nameinlink,capitalize]{cleveref}
\theoremstyle{plain}
\swapnumbers
\newtheorem{theorem}{Theorem}[section]
\newtheorem{lemma}[theorem]{Lemma}
\newtheorem{proposition}[theorem]{Proposition}
\newtheorem{corollary}[theorem]{Corollary}
\newtheorem*{mainthm}{Main Theorem}
\theoremstyle{definition}
\newtheorem{definition}[theorem]{Definition}

\newtheorem{problem}{Problem}
\theoremstyle{remark}
\newtheorem{remark}[theorem]{Remark}
\newcommand{\defbb}[1]{\csdef{#1}{\mathbb{#1}}}
\forcsvlist{\defbb}{F, C, R, Z, N, E}

\newcommand{\defeq}{\coloneq}

\newcommand{\ip}[1]{\langle #1 \rangle}

\newcommand{\cf}{\textsl{cf.}~}
\newcommand{\eg}{\textsl{e.\,g.}}
\newcommand{\Flag}{\mathcal{F}l}
\DeclareMathOperator{\AGL}{AGL}
\DeclareMathOperator{\AGAL}{A\Gamma L}
\DeclareMathOperator{\PGL}{PGL}
\DeclareMathOperator{\PSL}{PSL}
\DeclareMathOperator{\Aut}{Aut}
\DeclareMathOperator{\Span}{Span}
\makeatletter
\renewcommand{\eqref}[1]{\textup{\hyperref[#1]{\tagform@{\ref*{#1}}}}}
\makeatother
\renewcommand{\:}{\colon}
\title[$1$- and $2$-orbit polytopes from $\AGL(1, q)$]{Polytopes with at most two flag orbits from~$\AGL(1, q)$}
\author[Evan Angelone]{Evan Angelone}
\address{Department of Mathematics, Northeastern University, Boston, MA 02115}
\email{\href{mailto:griggs.e@northeastern.edu}{griggs.e@northeastern.edu}, \href{mailto:epangelone@icloud.com}{epangelone@icloud.com}}
\keywords{Abstract polytope, two-orbit polytope, chiral polyhedron, regular map, edge-transitive map, Petrie dual, generalized Paley map, affine group}
\subjclass[2020]{Primary 52B15; Secondary 05C10, 05E18, 20B25, 51M20}
\hypersetup{
	pdfinfo={
			Title={Polytopes with at most two flag orbits from AGL(1, q)},
			Author={Evan Angelone},
			Keywords={Abstract polytope, two-orbit polytope, chiral polyhedron, regular map, edge-transitive map, Petrie dual, generalized Paley map, affine group},
			Subject={We classify the two-orbit polytopes whose automorphism groups are isomorphic to subgroups of the affine group AGL(1, q) for odd prime powers q > 3, together with the regular polytopes having such a subgroup of index 2. In rank 3, only the chiral class 2\_∅ and the classes 2\_0 and 2\_2 occur. Apart from one dual pair of regular polyhedra of types \{p, 2p\} and \{2p, p\} when q is not prime, every example is built from the chiral polyhedra P(a) constructed by the author and Schulte, which as maps are the generalized Paley maps of Jones and their duals. The examples in 2\_0 and 2\_2 are the Petrials of the P(a) that are polyhedra, and the duals of these Petrials; a single condition on a decides whether P(a) and its Petrial are regular. In rank d ≥ 4, no two-orbit polytope arises, and the only regular one is \{p, 2, p\}, for q not prime.}
		}
}

\begin{document}
\begin{abstract}
	We classify the two-orbit polytopes whose automorphism groups are isomorphic to subgroups of the affine group $\AGL(1, q)$ for odd prime powers $q = p^l > 3$, together with the regular polytopes having such a subgroup of index $2$. In rank $3$, only the chiral class $2_\emptyset$ and the classes $2_0$ and $2_2$ occur. Apart from one dual pair of regular polyhedra of types $\{p, 2p\}$ and $\{2p, p\}$ when $q$ is not prime, every example is built from the chiral polyhedra $\mathcal{P}(a)$ constructed by the author and Schulte, which as maps are the generalized Paley maps of Jones and their duals. The examples in $2_0$ and $2_2$ are the Petrials of the $\mathcal{P}(a)$ that are polyhedra, and the duals of these Petrials; a single condition on $a$ decides whether $\mathcal{P}(a)$ and its Petrial are regular. In rank $d \geq 4$, no two-orbit polytope arises, and the only regular one is $\{p, 2, p\}$, for $q$ not prime.
\end{abstract}
\maketitle
\thispagestyle{empty}

\section*{Introduction} 
	\noindent Abstract polytopes generalize the face lattices of convex polytopes and of tessellations \cite{mcmullen2002abstract,pellicer2025abstract}. The abstract polytopes of rank $3$, the \emph{polyhedra}, are essentially maps on closed surfaces. The symmetry of a polytope is measured by the number of orbits of its automorphism group on its flags. The polytopes with one flag orbit are the \emph{regular} ones, and next come the \emph{two-orbit polytopes}. As observed by Hubard \cite{hubard2010twoorbitpolyhedra} (see Hubard and Schulte \cite{hubard2026twoorbitpolytopes} for arbitrary rank), a two-orbit polytope of rank $d$ is described by the set $I$ of ranks $i$ for which a flag $\Phi$ and its $i$-adjacent flag $\Phi^i$ lie in the same orbit. This gives $2^d - 1$ classes $2_I$, indexed by the proper subsets $I$ of $\{0, \dots, d - 1\}$, and the class $2_\emptyset$ consists of the chiral polytopes \cite{schulte1991chiral,pellicer2025abstract}. In rank $3$ there are seven classes; six of them are among the fourteen classes of edge-transitive maps of Graver and Watkins \cite{graver1997edge,jones2019edgetransitive}. Hubard \cite{hubard2010twoorbitpolyhedra} described the automorphism groups of two-orbit polyhedra by distinguished generators, relations, and intersection conditions, and constructed two-orbit polyhedra from such groups. Pellicer and Williams \cite{pellicer2024twoorbit} described the geometric two-orbit polyhedra in $\E^3$ in the classes $2_0$ and $2_2$. Those in $2_0$ are the Petrials of chiral polyhedra, which turns out to be very relevant to this paper

	\smallskip
	A recurring theme, for polytopes and for maps alike, is to determine which groups occur as automorphism groups of highly symmetric objects, and to classify the objects with a given group; see, \eg, the survey \cite{leemans2021survey}. We do this for the affine groups of the line over a finite field of odd order. Let $p$ be an odd prime, $q = p^l$, and let $\AGL(1, q) \cong \F_q \rtimes \F_q^*$ be the group of maps $x \mapsto ax + b$ of $\F_q$ with $a \neq 0$. It is the sharply $2$-transitive Frobenius group of degree $q$, and a point stabilizer in $\PGL(2, q)$.

	\begin{definition}
		\label{def:arises}
		A two-orbit polytope \emph{arises from} $\AGL(1, q)$ if its automorphism group is isomorphic to a subgroup of $\AGL(1, q)$. A regular polytope \emph{arises from} $\AGL(1, q)$ if its automorphism group has a subgroup of index $2$ that is isomorphic to a subgroup of $\AGL(1, q)$.
	\end{definition}

	For regular polytopes we have to allow a subgroup of index $2$, since no regular polytope of rank at least $3$ has automorphism group isomorphic to a subgroup of $\AGL(1, q)$ \cite[Theorem 4.5(a)]{angelone2026chiral} (see \cref{lem:nonreg}).

	\smallskip
	In joint work with Schulte \cite{angelone2026chiral}, we constructed polyhedra $\mathcal{P}(a, b, c)$ from $\AGL(1, q)$, each chiral or directly regular, and asked which of them are regular. The present paper completes the classification, in every rank, of the polytopes with at most two flag orbits arising from $\AGL(1, q)$. We rely on \cite{angelone2026chiral} for the construction and basic properties of these polyhedra, which we recall in \cref{sec:chiral_polyhedra_from_the_affine_group}. Fix $a \in \F_q^* \setminus \{\pm 1\}$ (so $q \neq 3$), and let $\Gamma_a$ be the group generated by $\sigma_1 \: x \mapsto -a^{-1}x + 1$ and $\sigma_2 \: x \mapsto ax$. Then $\mathcal{P}(a) \defeq \mathcal{P}(a, 0, 1)$ is a polyhedron with distinguished rotations $\sigma_1$ and $\sigma_2$, and $\tau \defeq \sigma_1 \sigma_2 \: x \mapsto -x + 1$ is a half-turn about an edge; moreover, $\Gamma_a \cong \F_p(a) \rtimes \ip{-1, a}$ (\cref{lem:normal form}). Let $\mathcal{Q}_0(a)$ be the Petrial of $\mathcal{P}(a)$ (when it's a polyhedron) and $\mathcal{Q}_2(a)$ the dual of that Petrial. Let $o(a)$ be the multiplicative order of $a$; the condition ``$-1$ is a power of $p$ modulo $o(a)$'' below means that $a^{-1} = a^{p^k}$ for some $k$, that is, $a^{-1}$ is a Galois conjugate of $a$.

	\begin{mainthm}
		Let $q = p^l \neq 3$ be an odd prime power, and, for $a \in \F_q^* \setminus \{\pm 1\}$, let $o(a)$ be its order.
		\begin{enumerate}
			\item No regular polyhedron, and no two-orbit polyhedron in any of the classes $2_1, 2_{01}, 2_{12}, 2_{02}$, has automorphism group isomorphic to a subgroup of $\AGL(1, q)$.
			\item The chiral polyhedra arising from $\AGL(1, q)$ are the polyhedra $\mathcal{P}(a)$ such that $-1$ \ul{is not} a power of $p$ modulo $o(a)$ (see also \cite{jones2013paley}). The two-orbit polyhedra in the classes $2_0$ and $2_2$ arising from $\AGL(1, q)$ are the polyhedra $\mathcal{Q}_0(a)$ and $\mathcal{Q}_2(a)$, for the same values of $a$, subject to the additional condition that $o(a)$ is odd or $a \not\in \F_p$; they have types $\{2p, o(a)\}$ and $\{o(a), 2p\}$, respectively.
			\item The regular polyhedra arising from $\AGL(1, q)$ are the polyhedra $\mathcal{P}(a)$, $\mathcal{Q}_0(a)$, and $\mathcal{Q}_2(a)$ such that $-1$ \ul{is} a power of $p$ modulo $o(a)$, together with, if $q$ is not prime, a polyhedron $\mathcal{R}_p$ of type $\{p, 2p\}$ and its dual $\mathcal{R}_p^\delta$, each with $4p^2$-many flags.
			\item $\AGL(1, q)$ itself is the automorphism group of a two-orbit polyhedron in class $2_0$ (equivalently, $2_2$) if and only if $q$ is not prime or $q \equiv 3 \pmod{4}$, while it is the automorphism group of a chiral polyhedron for every $q$. \cite{angelone2026chiral}
			\item No two-orbit polytope of rank $d \geq 4$ arises from $\AGL(1, q)$, in any class. A regular polytope of rank $d \geq 4$ arises from $\AGL(1, q)$ if and only if $q$ is not prime and it is $\{p, 2, p\}$. \looseness=-1
		\end{enumerate}
		In \textup{(b)} and \textup{(c)}, $\mathcal{P}(a) \cong \mathcal{P}(a')$ if and only if $a' = a^{\pm p^k}$ for some $k$, and likewise for $\mathcal{Q}_0$ and $\mathcal{Q}_2$, while polyhedra from different families are never isomorphic.
	\end{mainthm}

	Part (a) is \cref{lem:nonreg,thm:big4}(a); part (b) is \cref{thm:big1,prop:reduction,thm:big3,thm:big4}; part (c) is \cref{prop:regular}; part (d) is \cref{thm:chiral}(e) and \cref{cor:fullgroup}; and part (e) is \cref{cor:higher} and \cref{rem:degenerate}. For a prime $q = p$, every $\mathcal{P}(a)$ is chiral, and two-orbit polyhedra in the classes $2_0$ and $2_2$ arise from $\AGL(1, p)$ if and only if $p$ is not a Fermat prime (\cref{cor:prime}).

	\smallskip
	Part (e) follows from \cref{thm:higher}, which says that for $d \geq 4$, the only free action with at most two flag orbits of a subgroup of $\AGL(1, q)$ on a polytope of rank $d$ is that of the rotation subgroup of $\{p, 2, p\}$, with $d = 4$ and $q$ not prime. That chiral polytopes of rank at least $4$ can't arise was already observed in \cite[Theorem 4.5(b)]{angelone2026chiral}; part (e) shows that this isn't a special feature of chirality, since every class is empty. Its proof doesn't use the rank-$3$ classification. Since $\AGL(1, q)$ has no two distinct commuting involutions, only a few classes $2_I$ are possible; \cref{lem:triple} rules out most of them, by forcing a distinguished generator to fix a face that it moves, and the remaining class $2_\emptyset$ forces the sections $\Phi_3/\Phi_0$ to be digons.

	The assumption that faces have at least three vertices and vertices lie on at least three edges is made only in rank $3$, where the classification needs it. In rank at least $4$, we allow digonal sections, and the regular polytope $\{p, 2, p\}$ is the one exception (\cref{rem:degenerate}).

	\subsection*{Relation to previous work} 
		Some of the chiral polyhedra $\mathcal{P}(a)$ appeared earlier, as the facets of the chiral $4$-polytopes with groups $\PGL(2, q)$ and $\PSL(2, q)$ constructed by Leemans, Moerenhout, and O'Reilly-Regueiro \cite{leemans2017projective} (\cref{rem:maps}). If $o(a)$ is even, then $\mathcal{P}(a)$ is, up to mirror image, the generalized Paley map of Jones \cite{jones2013paley}, and if $o(a)$ is odd, it is the dual of one (\cref{rem:maps}); for $a$ a generator of $\F_q^*$, these are the Biggs maps of $K_q$ \cite{biggs1971automorphisms,james1985complete}. Jones determined their isomorphism classes and reflexible members, and identified the Petrie duals of the Biggs maps, which, for $q$ not prime, are our $\mathcal{Q}_0(a)$ with $o(a) = q - 1$ (for $q$ prime, the Petrial is not a polyhedron by \cref{thm:big2}(b)), as the non-orientable edge-transitive embeddings of $K_q$ that are not regular \cite[Theorem 1.5]{jones2021complete}. In the framework of Li, Praeger, and Song \cite{li2024vertexrotary}, $\mathcal{P}(a)$ and $\mathcal{Q}_0(a)$ are the two vertex-rotary maps of the generating pair $(\sigma_2, \tau)$ of $\Gamma_a$; see also \cite{qu2020frobenius}.

		While this paper was in preparation, Shen \cite{shen2026chiral} independently obtained a complete classification of the chiral polytopes whose automorphism groups are isomorphic to subgroups of $\AGL(1, q)$, for $q$ both odd and even. Beyond the classification, Shen determines which of these chiral polyhedra are properly self-dual, improperly self-dual, or non-self-dual, and counts them up to isomorphism and duality \cite[Theorems 4.3 and 5.1]{shen2026chiral}. Where our two papers meet, namely for the chiral polyhedra $\mathcal{P}(a)$ with $q$ odd, the results agree, although they were obtained by different methods. Shen's normal form \cite[Lemma 3.3]{shen2026chiral} corresponds to our \cref{lem:normal form}, their description of the automorphism groups of the groups $\F_{p^e} \rtimes H$ \cite[Lemma 3.4]{shen2026chiral} is a stronger form of \cref{lem:galois}(a), and \cite[Theorem 4.1, Corollaries 4.2 and 5.2]{shen2026chiral} give the chirality criterion and the full automorphism group of \cref{thm:big3} for $\mathcal{P}(a)$, as well as the chiral half of part (b) of the Main Theorem. For $o(a)$ even, the chirality criterion for $\mathcal{P}(a)$ can also be deduced from Jones's reflexibility criterion for generalized Paley maps \cite[Section 2]{jones2013paley}, and the case of $o(a)$ odd then follows by duality (\cref{rem:jones}).

		It seems then that our papers are complementary, with Shen concentrating on chiral polytopes and ours on those which are not chiral. New here, then, are the classification of the non-chiral two-orbit polyhedra arising from $\AGL(1, q)$, the polytopality criterion for the Petrials (\cref{thm:big1}(a)), the fact that one and the same criterion decides the regularity of $\mathcal{P}(a)$, $\mathcal{Q}_0(a)$, and $\mathcal{Q}_2(a)$ (\cref{thm:big3}), the regular polyhedra arising from $\AGL(1, q)$, and the classification in rank at least $4$. The proofs rest on a normal form for the generating pairs (\cref{lem:normal form}) and on the fact that a free two-orbit action is determined by its group and distinguished generators (\cref{lem:rigidity}). The isomorphisms among the polyhedra in (b) and (c) are given by \cref{prop:iso} and \cref{rem:Qreduction}. As $o(a)$ and $o(-a)$ divide $q - 1$, they are prime to $p$, so the types $\{o(-a), o(a)\}$, $\{2p, o(a)\}$, $\{o(a), 2p\}$, $\{p, 2p\}$, and $\{2p, p\}$ of $\mathcal{P}(a)$, $\mathcal{Q}_0(a)$, $\mathcal{Q}_2(a)$, $\mathcal{R}_p$, and $\mathcal{R}_p^\delta$ (\cref{thm:chiral}(b), \cref{thm:big1}(c), \cref{prop:regular}(a)) are pairwise distinct, and polyhedra from different families are never isomorphic.

	\medskip
	Our paper is organized as follows: \Cref{sec:background_on_two_orbit_polyhedra} collects background on two-orbit polyhedra, including Hubard's construction for the class $2_0$. \Cref{sec:the_affine_group} contains the lemmas on subgroups of $\AGL(1, q)$. \Cref{sec:chiral_polyhedra_from_the_affine_group} recalls the polyhedra $\mathcal{P}(a, b, c)$ of \cite{angelone2026chiral}, and \cref{sec:non_chiral_two_orbit_polyhedra_from_the_affine_group} treats their Petrials. \Cref{sec:chirality_and_regularity} is about chirality and regularity, and \cref{sec:classification_in_rank_3} gives the classification in rank $3$. Finally, \cref{sec:rank_at_least_4} treats rank at least $4$.

\section{Background on two-orbit polyhedra} 
	\label{sec:background_on_two_orbit_polyhedra}
	\noindent We follow \cite{mcmullen2002abstract,pellicer2025abstract,hubard2010twoorbitpolyhedra,hubard2026twoorbitpolytopes}.

	\subsection{Polyhedra, maniplexes, and flags} 
		\label{sub:polyhedra_maniplexes_and_flags}
		We use the basic notions on abstract polyhedra (faces, flags, the diamond condition, strong flag-connectivity) as in \cite[Chapter 2]{mcmullen2002abstract}. For a polyhedron $\mathcal{P}$, write $\Flag(\mathcal{P})$ for the set of its flags, $\Phi_i$ for the $i$-face of a flag $\Phi$, and $\Phi^i$ for its $i$-adjacent flag. We will write $\Phi^{i_1 \cdots i_k} \defeq (\Phi^{i_1 \cdots i_{k - 1}})^{i_k}$ so that adjacencies are applied left-to-right. Then $\Phi^{ii} = \Phi$, and $\Phi^{02} = \Phi^{20}$. We assume throughout that every face has at least three vertices, and that every vertex lies on at least three edges. If all faces are $s$-gons and all vertices are $t$-valent, then $\mathcal{P}$ is of \emph{type} $\{s, t\}$. An $s$-gonal face (as an element of the poset) lies in $2s$-many flags, which are met in the cyclic order $\Phi, \Phi^0, \Phi^{01}, \dots$ going around it (as a geometric figure). Similarly, a $t$-valent vertex lies in $2t$-many flags, met in the order $\Phi, \Phi^1, \Phi^{12}, \dots$, and an edge lies in the four flags $\Phi, \Phi^0, \Phi^2, \Phi^{02}$.

		\smallskip
		The \emph{flag graph} of $\mathcal{P}$ has vertex set $\Flag(\mathcal{P})$ with an edge of color $i$ joining $i$-adjacent flags. Let $r_i$ be the permutation of $\Flag(\mathcal{P})$ mapping $\Lambda \mapsto \Lambda^i$. Generally speaking, a \emph{maniplex} (of rank $3$) is a connected graph with edges colored $0, 1, 2$, such that the edges of each color form a perfect matching, and the edges of colors $0$ and $2$ form a disjoint union of $4$-cycles. \cite{wilson2012maniplexes,garzavargas2018polytopality} The vertices of a maniplex are its \emph{flags}, and $r_i$ maps a flag to the other end of its edge of color $i$. Its \emph{$i$-faces} are the orbits of $\ip{r_k \mid k \neq i}$. Maniplexes of rank $3$ are the same as maps on closed surfaces. \cite{wilson2012maniplexes} An \emph{automorphism} of a maniplex is a permutation of its flags which also commutes with $r_0, r_1, r_2$. Whenever we say that a group acts (freely) on a maniplex or on a polytope, we mean that it acts (freely) by automorphisms. The flag graph of a polyhedron is a maniplex, and every permutation of $\Flag(\mathcal{P})$ commuting with the $r_i$ is induced by a unique automorphism of $\mathcal{P}$. Thus $\Gamma(\mathcal{P}) \defeq \Aut(\mathcal{P})$ is the automorphism group of the flag graph, acting freely on the flags. We call a maniplex \emph{polytopal} if it is isomorphic to the flag graph of a polyhedron. The polyhedron is then determined by the maniplex, since, by strong flag-connectivity, the flags containing a given $i$-face form an orbit of $\ip{r_k \mid k \neq i}$, and two faces are incident if and only if the corresponding sets of flags intersect.

		\smallskip
		By convention, we take all permutations of flags (including automorphisms) to act on the right. Let
		\begin{align*}
			\mathcal{U} \defeq \ip{u_0, u_1, u_2 \mid u_0^2 = u_1^2 = u_2^2 = (u_0 u_2)^2 = 1}
		\end{align*}
		act on the flags of every maniplex via $\Lambda u_i \defeq \Lambda r_i$, so that $\Lambda u_{i_1} \dots u_{i_k} = \Lambda^{i_1 \cdots i_k}$. We thus identify the word $u_{i_1} \cdots u_{i_k}$ with the string $i_1 \cdots i_k$. Automorphisms commute with this action. In particular, if $\Phi \gamma = \Phi^u$ and $\Phi \gamma' = \Phi^w$ for strings $u$ and $w$, then $\Phi(\gamma \gamma') = \Phi^u \gamma' = (\Phi \gamma')^u$, that is,
		\begin{align}
			\Phi (\gamma \gamma') = \Phi^{w u}. \label{eq:aut}
		\end{align}

		\smallskip
		The \emph{dual} $\mathcal{P}^\delta$ of a polyhedron $\mathcal{P}$ has the same flags, with $i$-adjacency in $\mathcal{P}^\delta$ being the $(2 - i)$-adjacency in $\mathcal{P}$, and $\Gamma(\mathcal{P}^\delta) = \Gamma(\mathcal{P})$. A polyhedron (or maniplex) is \emph{orientable} if its flag graph is bipartite. The \emph{Petrie polygons} of $\mathcal{P}$ are the orbits of $\ip{r_0 r_2, r_1}$, and the \emph{Petrial} of the flag graph $\mathcal{M} = \Flag(\mathcal{P})$ is the maniplex $\mathcal{M}^\pi \defeq (\Flag(\mathcal{P}); r_0 r_2, r_1, r_2)$, whose $0$-, $1$-, and $2$-adjacencies are $r_0 r_2$, $r_1$, and $r_2$. Its vertices and edges are those of $\mathcal{P}$, and its $2$-faces are the Petrie polygons. In the language of maps, $\mathcal{M}^\pi$ is the Petrie dual. \cite{jones1983operations,wilson1979operators} If $\mathcal{M}^\pi$ is polytopal, we say that the Petrial of $\mathcal{P}$ is a polyhedron and write $\mathcal{P}^\pi$ for it; for regular polyhedra, this is the Petrial of \cite[Section 7B]{mcmullen2002abstract}. A permutation of flags commutes with $r_0, r_1, r_2$ if and only if it commutes with $r_0 r_2, r_1, r_2$, hence $\Gamma(\mathcal{P}^\pi) = \Gamma(\mathcal{P})$ as permutation groups of the common flag set, and $\mathcal{P} \cong \mathcal{P}'$ if and only if $\mathcal{P}^\pi \cong (\mathcal{P}')^\pi$ whenever both Petrials are polyhedra.

		\smallskip
		We'll also need polytopes of higher rank, but only in \cref{sec:rank_at_least_4}. We use \emph{(abstract) polytopes} of rank $d$ as defined in \cite[Section 2]{angelone2026chiral} and \cite[Chapter 2]{mcmullen2002abstract}. A flag $\Phi$ has an $i$-adjacent flag $\Phi^i$ for each $0 \leq i \leq d - 1$, and $\Phi^{ik} = \Phi^{ki}$ whenever $|i - k| \geq 2$. For faces $F < G$, the \emph{section} $G/F \defeq \{H \mid F \leq H \leq G\}$ is a polytope of rank $\operatorname{rank} G - \operatorname{rank} F - 1$; the sections of rank $2$ are polygons. The \emph{facets} are the faces of rank $d - 1$, identified with the sections $F/F_{-1}$, and the \emph{vertex-figure} at a vertex $F_0$ is the section $F_d/F_0$. The assumption that faces and vertex-figures have at least three edges is made only in rank $3$; polytopes of rank at least $4$ may have digonal sections.

	\subsection{Regular and chiral polyhedra} 
		\label{sub:regular_and_chiral_polyhedra}
		We use the standard notation for regular and chiral polyhedra by letting $\rho_0, \rho_1, \rho_2$ be the distinguished generators of the group of a regular polyhedron with $\Phi \rho_i \defeq \Phi^i$; the distinguished rotations $\sigma_1, \sigma_2$ of the group of a chiral polyhedron with $\Phi \sigma_1 = \Phi^{10}$ and $\Phi \sigma_2 = \Phi^{21}$, or $\sigma_1 = \rho_0 \rho_1$ and $\sigma_2 = \rho_1 \rho_2$ in the regular case, which generate the rotation subgroup $\Gamma^+(\mathcal{P})$; and the half-turn $\tau \defeq \sigma_1 \sigma_2$ about the base edge, where $\Phi \tau = \Phi^{2110} = \Phi^{02}$ by \eqref{eq:aut}. A regular polyhedron $\mathcal{P}$ is \emph{directly regular} if $\Gamma^+(\mathcal{P})$ has index $2$; chiral and directly regular polyhedra are orientable. We note the \emph{chirality criterion} \cite{schulte1991chiral}, which says that, if $\Gamma = \ip{\sigma_1, \sigma_2}$ is such that $\sigma_1, \sigma_2$ have orders at least $3$, $(\sigma_1 \sigma_2)^2 = 1$, and $\ip{\sigma_1} \cap \ip{\sigma_2} = 1$, then $\Gamma$ is the group of a chiral polyhedron or the rotation subgroup of a directly regular polyhedron (with distinguished rotations $\sigma_1, \sigma_2$), and further that this polyhedron is regular if and only if $\Gamma$ admits an involutory automorphism $\theta$ inverting $\sigma_2$ and fixing $\tau$. \looseness=-1

	\subsection{Two-orbit polyhedra} 
		\label{sub:two_orbit_polyhedra}
		Let $\Gamma$ act freely on a rank $3$ maniplex $\mathcal{M}$ with exactly two flag orbits. Hubard originally noted\footnote{She used that $\Gamma = \Gamma(\mathcal{P})$, but only freeness mattered.} in \cite{hubard2010twoorbitpolyhedra} that, for each $i \in \{0, 1, 2\}$, either $\Phi$ and $\Phi^i$ lie in the same $\Gamma$-orbit for every flag $\Phi$, or for none at all.

		\begin{definition}
			If $I$ is the set of ranks $i$ for which $\Phi$ and $\Phi^i$ lie in the same $\Gamma$-orbit, we say that $\Gamma$ acts on $\mathcal{M}$ \emph{in class $2_I$}. A two-orbit polyhedron $\mathcal{P}$ is \emph{in class $2_I$} if $\Gamma(\mathcal{P})$ acts on it in class $2_I$. \cite{hubard2010twoorbitpolyhedra}
		\end{definition}

		The set $I$ is a proper subset of $\{0, 1, 2\}$ (otherwise there would be only $1$ orbit!) since the flag graph is connected. Thus $2_\emptyset$ is the class of chiral polyhedra, and duality maps the class $2_I$ to $2_{\{2 - i \,\mid\, i \in I\}}$ (or $2_{2 - I}$, for short). Every subgroup of index $2$ in the automorphism group of a regular polyhedron acts on it in one of the $7 = 2^3 - 1$ classes.

		\smallskip
		Fix a base flag $\Phi$. The quotient of $\mathcal{M}$ by $\Gamma$ is the \emph{symmetry type graph} $T$ of $\mathcal{M}$ with respect to $\Gamma$: it has one vertex for each flag orbit, a semi-edge of color $i$ at each vertex for every $i \in I$, and an edge of color $k$ joining the two vertices for every $k \not\in I$. See \cite{cunningham2015symmetry} for a full treatment of these symmetry type graphs. A word $w = u_{i_1} \cdots u_{i_k}$ therefore traces a walk in $T$, which is closed exactly when $w$ contains an even number of letters $u_k$ with $k \not\in I$. For such $w$, following \cite[Section 5]{cunningham2015symmetry}, we let $\alpha_w = \alpha_{i_1 \cdots i_k}$ be the unique element of $\Gamma$ with $\Phi \alpha_w = \Phi^w$. Since the flag graph is connected, every element of $\Gamma$ is of this form, and, by \eqref{eq:aut},
		\begin{align}
			\alpha_{wv} = \alpha_v \alpha_w. \label{eq:reverse}
		\end{align}
		The \emph{distinguished generators} of $\Gamma$ with respect to $\Phi$ are $\rho_i$ ($\defeq \alpha_i$), $\alpha_{jk}$, and $\alpha_{jij}$, for $i \in I$ and $j, k \not\in I$. \cite{hubard2010twoorbitpolyhedra,hubard2026twoorbitpolytopes} For any fixed $j \not\in I$, the elements $\rho_i$ and $\alpha_{jij}$ ($i \in I$), together with $\alpha_{kj}$ ($k \not\in I$), generate $\Gamma$, since the corresponding closed walks generate all closed walks in $T$ at the vertex of $\Phi$; see \cite[Section 5]{cunningham2015symmetry}, but note that there $\Gamma = \Aut(\mathcal{M})$; the argument concerns only walks in $T$, and so applies to any $\Gamma$ acting freely.

		For the relations among the distinguished generators, and for generators of the stabilizers of faces, we refer to \cite[Section 4]{hubard2026twoorbitpolytopes}, but we'll list the relations and stabilizers we'll need for this paper here. For chiral polyhedra, $\sigma_1 = \alpha_{10}$, $\sigma_2 = \alpha_{21}$, and $\tau = \alpha_{02}$. By \eqref{eq:reverse} and the relations of $\mathcal{U}$, we have, generally, that $\alpha_{kj} = \alpha_{jk}^{-1}$ and $\alpha_{kik} = \alpha_{jk} \alpha_{jij} \alpha_{kj}$; moreover, $\alpha_{jij} = \rho_i$ if $|i - j| \geq 2$, and $\alpha_{02} = \alpha_{20}$ is an involution whenever $0, 2 \not\in I$. For $J \subseteq \{0, 1, 2\}$, the stabilizer (in $\Gamma$) of the faces $\Phi_m$ with $m \in J$ is generated by the $\rho_i$ with $i \in I \setminus J$, the $\alpha_{jk}$ with $j, k \not\in I \cup J$, and the $\alpha_{jij}$ with $i \in I \setminus J$ and $j \not\in I \cup J$. \cite[Lemma 4.2]{hubard2026twoorbitpolytopes} For this paper, we'll be considering groups acting in the class $2_0$, which the next lemma deals with.

		\begin{lemma}
			\label{lem:stab20}
			Let $\Gamma$ act freely in class $2_0$ on a polyhedron $\mathcal{Q}$ of type $\{s, t\}$, with distinguished generators $\rho_0$ and $\alpha_{21}$ with respect to a base flag $\Phi$. Then $\Gamma = \ip{\rho_0, \alpha_{21}}$, and:
			\begin{enumerate}
				\item the stabilizers (in $\Gamma$) of $\Phi_0$, $\Phi_1$, and $\Phi_2$ are, respectively, $\ip{\alpha_{21}}$ (of order $t$), $\ip{\rho_0}$, and the dihedral group $\ip{\rho_0, \alpha_{101}} = \ip{\rho_0, \alpha_{21} \rho_0 \alpha_{21}^{-1}}$ of order $s$; in particular, $s$ is even;
				\item the following relations and intersection condition hold:
				\begin{align}
					\rho_0^2 = \alpha_{21}^t = (\rho_0 \, \alpha_{21} \, \rho_0 \, \alpha_{21}^{-1})^{s/2} = 1, \label{gens of 2zero} \\
					\ip{\alpha_{21}} \cap \ip{\rho_0,\, \alpha_{21} \, \rho_0 \, \alpha_{21}^{-1}} = 1. \label{int20}
				\end{align}
			\end{enumerate}
		\end{lemma}
		For $\Gamma = \Gamma(\mathcal{Q})$, item (a) is \cite[(24)]{hubard2026twoorbitpolytopes}, and \eqref{gens of 2zero}, \eqref{int20} are \cite[(13), (14)]{hubard2010twoorbitpolyhedra}. A polyhedron on which a group acts freely in class $2_0$ (or $2_\emptyset$) always has a type. Indeed, as $1 \not\in I$, every flag is $\Phi \gamma$ or $\Phi^1 \gamma$ with $\gamma \in \Gamma$, and $\Phi, \Phi^1$ share their vertex and face, so $\Gamma$ is transitive on vertices and on faces. \looseness=-1
		\begin{proof}
			Let $F$ be one of $\Phi_0, \Phi_1, \Phi_2$. Since the action is free, $\gamma \mapsto \Phi \gamma$ is a bijection from the stabilizer of $F$ onto the set of flags in $\Phi \Gamma$ containing $F$. In class $2_0$, a $0$-step preserves the orbit while $1$- and $2$-steps swap it. Going around $\Phi_0$ alternates $1$- and $2$-steps, so $t$ of its $2t$ flags lie in $\Phi \Gamma$. Since $\alpha_{21}$ fixes $\Phi_0$ and has order $t$, the stabilizer is $\ip{\alpha_{21}}$. Of the flags at $\Phi_1$, only $\Phi$ and $\Phi^0 = \Phi \rho_0$ lie in $\Phi \Gamma$. Going around $\Phi_2$, only the $1$-steps change the orbit, so the flags at $\Phi_2$ in $\Phi \Gamma$ are the $s$-many flags $\Phi x$ with $x$ a word in $\{u_0, u_1\}$ containing an even number of letters $u_1$. Such words are products of $u_0$ and $u_1 u_0 u_1$, so by \eqref{eq:reverse}, the stabilizer is $\ip{\rho_0, \alpha_{101}}$, of order $s$, generated by two involutions. Those involutions are distinct as $\Phi^0 \neq \Phi^{101}$ (since the face has at least three edges), and so that stabilizer is dihedral of order $s = 2 \, o(\rho_0 \alpha_{101})$, thereby giving (a) and \eqref{gens of 2zero}. An element of the intersection in \eqref{int20} fixes $\Phi_0$ and $\Phi_2$, so it either maps $\Phi$ to itself, or to $\Phi^1 \not\in \Phi \Gamma$, and so it must be trivial.
		\end{proof}

		\smallskip
		Everything in this subsection up to \cref{lem:stab20} carries over to polytopes (and maniplexes) of rank $d$ with the obvious changes \cite{hubard2026twoorbitpolytopes}, and \cref{lem:rigidity} below is stated in every rank; again, the case $d \geq 4$ is only needed in \cref{sec:rank_at_least_4}. The group $\mathcal{U}$ is replaced by the group with involutory generators $u_0, \dots, u_{d - 1}$ and relations $(u_i u_k)^2 = 1$ for $|i - k| \geq 2$, and \eqref{eq:aut} and \eqref{eq:reverse} still hold. A group $\Gamma$ acting freely with two flag orbits acts in a class $2_I$ for a proper subset $I$ of $\{0, \dots, d - 1\}$, and the distinguished generators $\rho_i$, $\alpha_{jk}$, $\alpha_{jij}$ ($i \in I$; $j, k \notin I$) are defined as before. Moreover, $\alpha_{jij} = \rho_i$ if $|i - j| \geq 2$, and $\alpha_{jk}$ is an involution if $|j - k| \geq 2$.

		\subsubsection{From groups} 
			\label{ssub:from_groups}
			Conversely, Hubard constructs in \cite[Section 5]{hubard2010twoorbitpolyhedra} two-orbit polyhedra from groups. We need the class $2_0$ for this paper. Let $\Gamma = \ip{\rho, \alpha}$ be as in \cref{prop:hubard}, below, and put
			\begin{align*}
				\Delta_0 \defeq \ip{\alpha}, \quad \Delta_1 \defeq \ip{\rho}, \quad D' \defeq \ip{\rho, \alpha^{-1} \rho \alpha}, \quad \text{and} \quad \Delta_2 \defeq D' \cup \alpha D'.
			\end{align*}
			The $i$-faces of Hubard's polyhedron are the sets $\Delta_i \gamma$ with $\gamma \in \Gamma$, and two faces (of differing ranks) are incident if and only if they intersect. The following is \cite[Theorem 18]{hubard2010twoorbitpolyhedra}, though the intersection condition appears to have erroneously printed $\cup$ in place of the obviously intended $\cap$. \looseness=-1
			\begin{proposition}[Hubard]
				\label{prop:hubard}
				Let $\Gamma = \ip{\rho, \alpha}$ be a group in which $\rho$ is an involution, $\alpha$ has order $t \geq 3$, $\rho \alpha \rho \alpha^{-1}$ has order $m \geq 2$, and
				\begin{align*}
					\ip{\alpha} \cap \ip{\rho, \alpha \rho \alpha^{-1}} = 1.
				\end{align*}
				Then there is a polyhedron $\mathcal{Q}$ of type $\{2m, t\}$ with $\Gamma \leq \Gamma(\mathcal{Q})$, such that $\Gamma$ acts on $\mathcal{Q}$ in class $2_0$ with distinguished generators $\rho_0 = \rho$ and $\alpha_{21} = \alpha$ with respect to some base flag. If $\Gamma$ has an automorphism $\theta$ with $\theta(\rho) = \rho$ and $\theta(\alpha) = \alpha^{-1}$, then $\mathcal{Q}$ is regular and $\Gamma$ has index $2$ in $\Gamma(\mathcal{Q})$; otherwise, $\mathcal{Q}$ is a two-orbit polyhedron in class $2_0$ with $\Gamma(\mathcal{Q}) = \Gamma$.
			\end{proposition}

			Hubard's theorem does not name the distinguished generators; we'll now show that they are $\rho, \alpha$ with respect to the base flag $\Phi^2$, where $\Phi \defeq \{\Delta_0, \Delta_1, \Delta_2\}$.

			Note first that the sets $\Delta_0, \Delta_1, \Delta_2$ contain the identity, so $\Phi$ is, indeed, a flag. Since $\rho \in \Delta_1 \cap D'$, (right) multiplication by $\rho$ fixes $\Delta_1$ and $\Delta_2$. Conjugating the intersection condition by $\alpha$ gives $\ip{\alpha} \cap D' = 1$ so that $\rho \not\in \Delta_0$, and $\Phi \rho = \Phi^0$. Next, see that $\alpha \not\in \Delta_1$, as $t \geq 3$ and $\alpha \in \Delta_0 \cap \Delta_1 \alpha \cap \alpha D'$; so the edge $\Delta_1 \alpha \neq \Delta_1$ is incident with $\Delta_0$ and $\Delta_2$, and $\Phi^1 = \{\Delta_0, \Delta_1 \alpha, \Delta_2\}$. The flag $\Phi \alpha = \{\Delta_0, \Delta_1 \alpha, \Delta_2 \alpha\}$ shares its vertex and edge with $\Phi^1$, so $\Phi \alpha \in \{\Phi^1, \Phi^{12}\}$. If $\Phi \alpha = \Phi^1$, then $\Phi \alpha^2 = (\Phi \alpha)^1 = \Phi$, so $\alpha^2 = 1$\textemdash a contradiction. Hence $\Phi \alpha = \Phi^{12}$, and
			\begin{align*}
				\Phi^2 \rho = \Phi^{02} = (\Phi^2)^0, \quad \text{and} \quad \Phi^2 \alpha = \Phi^{122} = \Phi^1 = (\Phi^2)^{21}.
			\end{align*}
			As a sanity check, see that $\Phi \alpha^{-1} = \Phi^{21}$, so, with respect to $\Phi$, the distinguished generators are $\rho$ and $\alpha^{-1}$, and item (a) of \cref{lem:stab20} gives that the stabilizer of $\Delta_2$ is $\ip{\rho, \alpha^{-1} \rho \alpha} = D'$; indeed, right multiplication by $D'$ preserves $\Delta_2 = D' \cup \alpha D'$.

		\subsubsection{Isomorphisms and orientability} 
			\label{ssub:isomorphisms_and_orientability}
			The next lemma says that a two-orbit action is determined by its group and distinguished generators. We include a short proof, since we apply it to maniplexes and to actions of subgroups of index $2$, whereas \cite{hubard2010twoorbitpolyhedra,hubard2026twoorbitpolytopes} work with the full automorphism group of a polytope. We state it in every rank $d$, since \cref{sec:rank_at_least_4} uses it for $d = 4$.

			\begin{lemma}
				\label{lem:rigidity}
				Let $\Gamma, \Gamma'$ act freely on maniplexes $\mathcal{M}, \mathcal{M}'$ of rank $d$, respectively, each with exactly two flag orbits in the same class $2_I$, where $I$ is a proper subset of $\{0, \dots, d - 1\}$, with base flags $\Phi, \Phi'$. Denote the distinguished generators with respect to $\Phi'$ by primes. Let $j \not\in I$.
				\begin{enumerate}
					\item If $\psi \: \Gamma \to \Gamma'$ is an isomorphism with $\psi(\rho_i) = \rho_i'$ and $\psi(\alpha_{jij}) = \alpha_{jij}'$ for $i \in I$, and $\psi(\alpha_{ij}) = \alpha_{ij}'$ for $i \not\in I$, then $\Psi(\Phi \gamma) \defeq \Phi' \, \psi(\gamma)$ and $\Psi(\Phi^j \gamma) \defeq (\Phi')^j \, \psi(\gamma)$ ($\gamma \in \Gamma$) define an isomorphism $\Psi \: \mathcal{M} \to \mathcal{M}'$ with $\Psi(\Phi) = \Phi'$ and $\Psi(\Lambda \gamma) = \Psi(\Lambda) \, \psi(\gamma)$.
					\item If $\mathcal{P}$ is a two-orbit polytope of rank $d$ in class $2_I$, then $\Gamma(\mathcal{P})$ has no automorphism interchanging $\rho_i \leftrightarrow \alpha_{jij}$ for every $i \in I$ which also maps $\alpha_{ij} \mapsto \alpha_{ji}$ for every $i \not\in I$.
				\end{enumerate}
			\end{lemma}
			\begin{proof}
				(a) Both actions are in class $2_I$, so they have a common symmetry type graph $T$, and every word $w$ tracing a closed walk in $T$ at the vertex of the base flag gives elements $\alpha_w \in \Gamma$ and $\alpha'_w \in \Gamma'$. The maps $w \mapsto \psi(\alpha_w)$ and $w \mapsto \alpha'_w$ reverse products by \eqref{eq:reverse}, and by the hypothesis they agree on the words $u_i$ and $u_j \, u_i \, u_j$ ($i \in I$) and $u_i \, u_j$ ($i \not\in I$). The corresponding walks generate all such closed walks (see again \cite[Section 5]{cunningham2015symmetry}), so $\psi(\alpha_w) = \alpha'_w$ for every such $w$. Every flag of $\mathcal{M}$ is uniquely of the form $\Phi \gamma$ or $\Phi^j \gamma$ (and similarly for $\mathcal{M}'$), so $\Psi$ is a well-defined bijection with $\Psi(\Lambda \gamma) = \Psi(\Lambda) \, \psi(\gamma)$, and it remains to show $\Psi(\Lambda^i) = (\Psi(\Lambda))^i$.

				First let $\Lambda = \Phi \gamma$ so that $\Lambda^i = \Phi^i \gamma$. If $i \in I$, then $\Phi^i = \Phi \alpha_i$, so
				\begin{align*}
					\Psi(\Lambda^i) = \Phi' \, \alpha_i' \, \psi(\gamma) = (\Phi')^i \, \psi(\gamma) = (\Psi(\Lambda))^i.
				\end{align*}
				Otherwise, if $i \not\in I$, then $\Phi^i = (\Phi^{ij})^j = \Phi^j \, \alpha_{ij}$, so
				\begin{align*}
					\Psi(\Lambda^i) = (\Phi')^j \, \alpha'_{ij} \, \psi(\gamma) = ((\Phi')^{ij})^j \, \psi(\gamma) = (\Psi(\Lambda))^i.
				\end{align*}
				Next let $\Lambda = \Phi^j \gamma$ so that $\Lambda^i = \Phi^{ji} \gamma$. If $i \not\in I$, then $\Phi^{ji} = \Phi \alpha_{ji}$ and
				\begin{align*}
					\Psi(\Lambda^i) = \Phi' \, \alpha'_{ji} \, \psi(\gamma) = (\Phi')^{ji} \, \psi(\gamma) = (\Psi(\Lambda))^i.
				\end{align*}
				Otherwise, if $i \in I$, then $\Phi^{ji} = (\Phi^{jij})^j = \Phi^j \, \alpha_{jij}$, and
				\begin{align*}
					\Psi(\Lambda^i) = (\Phi')^j \, \alpha'_{jij} \, \psi(\gamma) = (\Phi')^{ji} \, \psi(\gamma) = (\Psi(\Lambda))^i.
				\end{align*}
				This concludes the proof of (a).

				\smallskip
				(b) With respect to $\Phi^j$, the distinguished generators $\rho_i, \alpha_{jij}, \alpha_{ij}$ are, respectively, $\alpha_{jij}, \rho_i, \alpha_{ji}$. \cite[(25)]{hubard2026twoorbitpolytopes} For example, $\Phi^j \, \alpha_{jij} = (\Phi^{jij})^j = (\Phi^j)^i$. So an automorphism $\theta \in \Aut(\Gamma)$ as in (b) satisfies the hypotheses of (a) for $\mathcal{M} = \mathcal{M}'$ the flag graph of $\mathcal{P}$, $\Phi' = \Phi^j$, and $\psi = \theta$, so (a) yields an automorphism of $\mathcal{P}$ identifying $\Phi$ with $\Phi^j$. This contradicts that $j \not\in I$.
			\end{proof}

			For chiral polyhedra and $j = 2$, the condition in (b) reads $\theta(\sigma_2) = \sigma_2^{-1}$ and $\theta(\tau) = \tau$; for the classes $2_0$ (with $j = 2$) and $2_2$ (with $j = 0$), it reads $\theta(\rho) = \rho$ and $\theta(\alpha) = \alpha^{-1}$ for $(\rho, \alpha) = (\rho_0, \alpha_{21})$ and $(\rho_2, \alpha_{01})$, respectively. This matches the dichotomy in \cref{prop:hubard}.

			\smallskip
			The next result concerns orientability.
			\begin{lemma}
				\label{lem:orient}
				Let $\Gamma$ act freely on a rank-$3$ maniplex $\mathcal{M}$ in class $2_0$, with distinguished generators $\rho_0, \alpha_{21}$. Then $\mathcal{M}$ is orientable if and only if there is a homomorphism $\varepsilon \: \Gamma \to \{\pm 1\}$ with $\varepsilon(\rho_0) = -1$ and $\varepsilon(\alpha_{21}) = 1$.
			\end{lemma}
			\begin{proof}
				Let $\Phi$ be the base flag. Given $\varepsilon$, every flag is uniquely $\Phi \gamma$ or $\Phi^1 \gamma$, so we set $B(\Phi \gamma) \defeq \varepsilon(\gamma)$ and $B(\Phi^1 \gamma) \defeq -\varepsilon(\gamma)$. Using $(\Lambda \gamma)^i = \Lambda^i \gamma$ and the identities $\Phi^0 = \Phi \rho_0$, $\Phi^2 = (\Phi \alpha_{21})^1 = \Phi^1 \, \alpha_{21}$, $\Phi^{12} = \Phi \alpha_{21}^{-1}$, and $\Phi^{10} = (\Phi \alpha_{101})^1 = \Phi^1 \, \alpha_{101}$ with $\alpha_{101} = \alpha_{21} \, \rho_0 \, \alpha_{21}^{-1}$, one can check in each of the six cases that $B(\Lambda^i) = -B(\Lambda)$. Thus $B$ is a bipartition of the flags.

				Conversely, the bipartition of the connected flag graph is unique, so every $\gamma \in \Gamma$ either preserves or interchanges its two parts; let $\varepsilon(\gamma) = 1$ or $-1$, accordingly. Then $\varepsilon(\rho_0) = -1$ as $\Phi \rho_0 = \Phi^0$, and $\varepsilon(\alpha_{21}) = 1$ as $\Phi \alpha_{21} = \Phi^{21}$.
			\end{proof}

\section{The affine group \texorpdfstring{$\AGL(1, q)$}{AGL(1,q)}} 
	\label{sec:the_affine_group}
	\noindent As in \cite{angelone2026chiral}, we let $p$ be an odd prime, $q = p^l$, and $\AGL(1, q)$ the group of affine maps $\alpha(a, b)$ of $\F_q$ given by $\alpha(a, b)(x) = ax + b$, with $a \in \F_q^*$ and $b \in \F_q$. The product is composition so that
	\begin{align*}
		\alpha(a, b) \, \alpha(a', b') = \alpha(a a', ab' + b).
	\end{align*}
	We write
	\begin{align*}
		t_b \defeq \alpha(1, b), \quad \ell_a \defeq \alpha(a, 0), \quad \text{and} \quad i_c \defeq \alpha(-1, c),
	\end{align*}
	let $T = \{t_b \mid b \in \F_q\}$ be the translation subgroup, and let
	\begin{align*}
		\lambda \: \AGL(1, q) & \longrightarrow \F_q^*, \qquad \lambda(\alpha(a, b)) \defeq a
	\end{align*}
	be the linear-part homomorphism (whose kernel is $T$). For $a \in \F_q^*$, let $o(a)$ denote its multiplicative order. For an $\F_p$-affine subspace $W$ of $\F_q$ with direction space $\vec{W}$, let $D(W) \defeq \{i_w \mid w \in W\} \cup \{t_v \mid v \in \vec{W}\}$, and for $z \in \F_q$ let $\F_p \cdot z \defeq \{kz \mid k \in \F_p\}$.

	\begin{lemma}
		\label{lem:agl}
		\begin{enumerate}
			\item If $a \neq 1$, then $\alpha(a, b)$ has order $o(a)$ and a unique fixed point $b/(1 - a)$; non-trivial translations have order $p$ \cite[Lemma 3.1(d) and Section 3]{angelone2026chiral}. Thus the elements of order dividing $p$ are exactly the translations, and $\AGL(1, q)$ has no element of order $2p$. \looseness=-1
			\item The involutions of $\AGL(1, q)$ are exactly the $i_c$ with $c \in \F_q$ \cite[Lemma 3.1(e)]{angelone2026chiral}; $i_c$ fixes only $c/2$, and $i_b i_c = t_{b - c}$ \cite[Section 3]{angelone2026chiral}. In particular, no two distinct involutions commute. \looseness=-1
			\item $\alpha(u, v) \, \alpha(a, b) \, \alpha(u, v)^{-1} = \alpha(a, ub + (1 - a)v)$; in particular, $\alpha(u, v) \, t_b \, \alpha(u, v)^{-1} = t_{ub}$ and $\alpha(u, v) \, i_c \, \alpha(u, v)^{-1} = i_{uc + 2v}$.
			\item If $W$ is the $\F_p$-affine span of $w_1, \dots, w_k \in \F_q$, then $\ip{i_{w_1}, \dots, i_{w_k}} = D(W)$, a group of order $2 |\vec{W}|$, and every $\F_p$-affine bijection $f$ of $W$ onto an $\F_p$-affine subspace $W'$ of $\F_q$, with linear part $\vec{f}$, induces the isomorphism $i_w \mapsto i_{f(w)}$, $t_v \mapsto t_{\vec{f}(v)}$ of $D(W)$ onto $D(W')$. \looseness=-1
		\end{enumerate}
	\end{lemma}
	\begin{proof}
		Parts (a) and (b) are in \cite[Section 3]{angelone2026chiral}, except for the fixed points, which are immediate, and the last claims: in (a), $o(a)$ divides $q - 1$, which is prime to $p$, and in (b), $i_b i_c = t_{b - c}$ and $i_c i_b = t_{c - b}$ coincide only if $b = c$. Part (c) is a direct computation; since $\alpha(u, v)^{-1}(x) = (x - v)/u$, the left side maps $x$ to $u(a(x - v)/u + b) + v = ax + ub + (1 - a)v$. For (d), the identities $i_w i_{w'} = t_{w - w'}$, $t_v i_w = i_{w + v}$, $i_w t_v = i_{w - v}$, and $t_v t_{v'} = t_{v + v'}$ show that $D(W)$ is a group, and that the given map is a homomorphism, which is bijective since $f$ and $\vec{f}$ are. It contains the $i_{w_m}$ and is generated by them, since the $t_{w_m - w_1} = i_{w_m} i_{w_1}$ generate $\{t_v \mid v \in \vec{W}\}$ and $i_w = t_{w - w_1} i_{w_1}$.
	\end{proof}

	In particular, if a non-translation $g$ commutes with an element $h$, then $h$ fixes the fixed point of $g$ (as $h g h^{-1} = g$ fixes $h(v)$ for the fixed point $v$ of $g$). By (b) and (c), a non-trivial translation commutes with no involution.

	\begin{definition}
		\label{def:admissible}
		A triple $(a, b, c)$ with $a \in \F_q^* \setminus \{\pm 1\}$ and $b, c \in \F_q$ is \emph{admissible} if $c \neq 2b/(1 - a)$, that is, if $\alpha(a, b)$ and $i_c$ have different fixed points. For an admissible triple we set $g \defeq c - 2b/(1 - a) \neq 0$.
	\end{definition}

	\noindent The construction of \cite{angelone2026chiral} starts from $\sigma_2 = \alpha(a, b)$ and $\tau = i_c$ for an admissible triple. For $a \in \F_q^* \setminus \{\pm 1\}$, we define
	\begin{align*}
		\Gamma_a \defeq \ip{\ell_a, i_1}, \quad K \defeq \F_p(a), \quad d \defeq [K : \F_p], \quad \text{and} \quad n \defeq o(a).
	\end{align*}
	Since $a \in \F_{p^e}$ if and only if $n \mid p^e - 1$, the degree $d$ is the order of $p$ modulo $n$.

	\begin{lemma}
		\label{lem:normal form}
		Let $(a, b, c)$ be admissible, $\sigma_2 = \alpha(a, b)$, $\tau = i_c$, and $\Gamma = \ip{\sigma_2, \tau}$.
		\begin{enumerate}
			\item Conjugation by $\kappa \defeq \alpha(g^{-1},\, -g^{-1} b/(1 - a))$ is an isomorphism $\Gamma \to \Gamma_a$ mapping $\sigma_2, \tau$ to $\ell_a, i_1$.
			\item $\Gamma_a = \{\alpha(x, y) \mid x \in \ip{-1, a},\ y \in K\} \cong K \rtimes \ip{-1, a}$, of order $p^d N$, where $N \defeq |\ip{-1, a}|$ equals $n$ if $n$ is even and $2n$ if $n$ is odd. The translation subgroup of $\Gamma$ is $T \cap \Gamma = \{t_y \mid y \in gK\}$.
			\item $\Gamma = \AGL(1, q)$ if and only if $n = q - 1$, or $q \equiv 3 \pmod 4$ and $n = (q - 1)/2$ \cite[Theorem 4.1(g)]{angelone2026chiral}.
			\item There is a homomorphism $\varepsilon \colon \Gamma \to \{\pm 1\}$ with $\varepsilon(\sigma_2) = 1$ and $\varepsilon(\tau) = -1$ if and only if $n$ is odd.
		\end{enumerate}
	\end{lemma}
	\begin{proof}
		(a) By \cref{lem:agl}(c) with $u = g^{-1}$ and $v = -g^{-1} b/(1 - a)$, we get $ub + (1 - a)v = 0$ and $uc + 2v = g^{-1}(c - 2b/(1 - a)) = 1$.

		\smallskip
		(b) By \cref{lem:agl}(c), $\ell_a^k \, i_1 \, \ell_a^{-k} = i_{a^k}$, so $\Gamma_a$ contains $i_{a^k} i_1 = t_{a^k - 1}$ for all $k$. Since $a \neq 1$, the $\F_p$-span of $\{a^k - 1 \mid k \geq 1\}$ is $(a - 1) \Span_{\F_p} \{1, 1 + a, 1 + a + a^2, \dots\} = (a - 1) \F_p[a] = K$. Hence $t_y \in \Gamma_a$ for all $y \in K$, and $\ell_{-1} = t_{-1} i_1 \in \Gamma_a$. The set on the right is a subgroup containing $\ell_a$ and $i_1$, and it is contained in $\Gamma_a$, which proves the first claim. In the cyclic group $\F_q^*$, we have $-1 \in \ip{a}$ if and only if $n$ is even, which gives $N$. Finally, conjugation by $\kappa^{-1} = \alpha(g, b/(1 - a))$ maps $t_y$ to $t_{gy}$ by \cref{lem:agl}(c), so by (a), $T \cap \Gamma = \kappa^{-1} (T \cap \Gamma_a) \kappa = \{t_{gy} \mid y \in K\}$.

		\smallskip
		(c) This is \cite[Theorem 4.1(g)]{angelone2026chiral}, since $n = (q - 1)/\gcd(q - 1, m)$ if $a = \omega^m$ with $\F_q^* = \ip{\omega}$.

		\smallskip
		(d) By (a), we may assume $\Gamma = \Gamma_a$, $\sigma_2 = \ell_a$, and $\tau = i_1$. Any homomorphism $\varepsilon$ to $\{\pm 1\}$ is trivial on $T \cap \Gamma_a$, which has odd order, so by (b), it factors as $\bar{\varepsilon} \circ \lambda$ for a homomorphism $\bar{\varepsilon} \colon \ip{-1, a} \to \{\pm 1\}$. The conditions read $\bar{\varepsilon}(a) = 1$ and $\bar{\varepsilon}(-1) = -1$. If $n$ is even, then $-1 \in \ip{a}$ and no such $\bar{\varepsilon}$ exists. If $n$ is odd, then $\ip{-1, a} = \ip{-1} \times \ip{a}$, and the projection onto $\ip{-1}$ is such a $\bar{\varepsilon}$.
	\end{proof}

	Part (b) sharpens \cite[Theorem 4.1(e),(f)]{angelone2026chiral} by showing that the translation subgroup of $\Gamma$ has $\F_p$-dimension exactly $d = [\F_p(a) : \F_p]$. In particular, $\Gamma_a \leq \AGL(1, \F_p(a))$, so the parameter $q$ enters only through the field $\F_p(a)$. The next lemma is used in \cref{sec:rank_at_least_4}.

	\begin{lemma}
		\label{lem:pointstab}
		Let $\Gamma \leq \AGL(1, q)$ contain an involution $i_c$ and a non-translation $h$ with fixed point $v$. Then $i_{2v} \in \Gamma$.
	\end{lemma}
	\begin{proof}
		Let $a \defeq \lambda(h) \neq 1$ and $g \defeq c - 2v$, so that $h = \alpha(a, (1 - a)v)$. By \cref{lem:agl}(b),(c), $h \, i_c \, h^{-1} = i_{ac + 2(1 - a)v}$, so $h \, i_c \, h^{-1} \, i_c = t_{(a - 1)g} \in \Gamma$; and if $t_x \in \Gamma$, then $h \, t_x \, h^{-1} \, t_x^{-1} = t_{(a - 1)x} \in \Gamma$. So $t_{(a - 1)^k g} \in \Gamma$ for all $k \geq 1$. Taking $k = q - 1$ gives $t_g \in \Gamma$, as $(a - 1)^{q - 1} = 1$, and hence $i_{2v} = t_{-g} \, i_c \in \Gamma$.
	\end{proof}

	\begin{lemma}
		\label{lem:face group}
		Let $(a, b, c)$ be admissible, $\sigma_2 = \alpha(a, b)$, $\tau = i_c$, and $D \defeq \ip{\tau,\, \sigma_2 \tau \sigma_2^{-1}}$. Then $D = \{i_{c + z}, t_z \mid z \in \F_p \cdot (1 - a)g\}$ is dihedral of order $2p$, the element $\tau \sigma_2 \tau \sigma_2^{-1} = t_{(1 - a)g}$ has order $p$, and $\sigma_2^{\pm 1} \notin D$. Moreover, $\ip{\sigma_2} \cap D = 1$ if $n$ is odd or $a \notin \F_p$; otherwise, $\ip{\sigma_2} \cap D = \ip{\sigma_2^{n/2}}$ has order $2$.
	\end{lemma}
	\begin{proof}
		By \cref{lem:agl}(b),(c), $\sigma_2 \tau \sigma_2^{-1} = i_{ac + 2b}$ and $\tau \sigma_2 \tau \sigma_2^{-1} = t_{c - ac - 2b} = t_{(1 - a)g}$, where $(1 - a)g \neq 0$. The description of $D$ follows from \cref{lem:agl}(d) applied to the affine line $c + \F_p \cdot (1 - a)g$ spanned by $c$ and $ac + 2b$. All elements of $D$ have linear part $\pm 1$, while $\sigma_2^k$ has linear part $a^k$. So $\sigma_2^k \in D$ forces $a^k = \pm 1$; by \cref{lem:agl}(a), either $\sigma_2^k = 1$, or $n$ is even and $\sigma_2^k = \sigma_2^{n/2}$. In particular, $\sigma_2^{\pm 1} \notin D$, as $a^{\pm 1} \neq \pm 1$. For the intersection, by \cref{lem:normal form}(a) we may assume $\sigma_2 = \ell_a$ and $\tau = i_1$, so that $D = D(1 + \F_p \cdot (a - 1))$. Then $\ip{\ell_a} \cap D \subseteq \{1, \ell_{-1}\}$, and $\ell_{-1} \in \ip{\ell_a}$ if and only if $n$ is even. Finally, $\ell_{-1} = i_0 \in D$ if and only if $-1 = k(a - 1)$ for some $k \in \F_p$, which holds if and only if $a \in \F_p$.
	\end{proof}

	We denote by \eqref{ast} the condition
	\begin{equation}
		\text{$n = o(a)$ is odd, or $a \notin \F_p$}. \tag{\textasteriskcentered}\label{ast}
	\end{equation}
	For $n \mid q - 1$, the elements of order $n$ lie in $\F_p^*$ if and only if $n \mid p - 1$; hence, for $a$ of order $n$, condition \eqref{ast} fails exactly when $n$ is even and $n \mid p - 1$.

	\begin{lemma}
		\label{lem:galois}
		\begin{enumerate}
			\item Let $G, G' \leq \AGL(1, q)$ with $T \cap G \neq 1$, and let $\psi \colon G \to G'$ be an isomorphism. Then for every $\gamma \in G$, we have $\lambda(\psi(\gamma)) = \lambda(\gamma)^{p^k}$ for some $k \geq 0$.
			\item Let $(a, b, c)$ be admissible. Then $\Gamma = \ip{\sigma_2, \tau}$ admits an automorphism $\theta$ with $\theta(\sigma_2) = \sigma_2^{-1}$ and $\theta(\tau) = \tau$ if and only if $a^{-1} = a^{p^k}$ for some $k \geq 0$, that is, if and only if $d$ is even and $n \mid p^{d/2} + 1$. Such a $\theta$ is unique and involutory, and on $\Gamma_a$ it is conjugation by the field automorphism $x \mapsto x^{p^{d/2}}$.
		\end{enumerate}
	\end{lemma}
	\begin{proof}
		(a) By \cref{lem:agl}(a), $\psi$ maps the elements of order dividing $p$ to such elements, so it maps $T \cap G = \{t_y \mid y \in V\}$ onto $T \cap G' = \{t_y \mid y \in V'\}$ for non-zero $\F_p$-subspaces $V, V'$ of $\F_q$. Write $\psi(t_y) = t_{M(y)}$ with $M \colon V \to V'$ additive, hence $\F_p$-linear, and injective. Applying $\psi$ to $\gamma \, t_y \, \gamma^{-1} = t_{\lambda(\gamma) y}$ (\cref{lem:agl}(c)) gives $M(b y) = b' M(y)$ for $y \in V$, where $b \defeq \lambda(\gamma)$ and $b' \defeq \lambda(\psi(\gamma))$; in particular, $bV = V$. By induction and linearity, $M(f(b) \, y) = f(b') \, M(y)$ for all $f \in \F_p[x]$ and $y \in V$. Let $e \geq 1$ be least with $b^{p^e} = b$, and put $f(x) \defeq \prod_{j = 0}^{e - 1} (x - b^{p^j})$. Applying the Frobenius map $x \mapsto x^p$ to the coefficients of $f$ permutes the factors cyclically, so it fixes the coefficients, which therefore lie in $\F_p$. For $y \in V \setminus \{0\}$, we get $f(b') \, M(y) = M(f(b) \, y) = 0$ with $M(y) \neq 0$, so $f(b') = 0$, that is, $b' = b^{p^k}$ for some $k$.

		\smallskip
		(b) By \cref{lem:normal form}(a), we may assume $\Gamma = \Gamma_a$, $\sigma_2 = \ell_a$, and $\tau = i_1$. For $\varphi(x) = x^{p^k}$, we have $\varphi \, \alpha(x, y) \, \varphi^{-1} = \alpha(x^{p^k}, y^{p^k})$, so conjugation by $\varphi$ maps $\ell_a$ to $\ell_{a^{p^k}}$ and fixes $i_1$. If $a^{p^k} = a^{-1}$, it maps $\Gamma_a$ onto $\ip{\ell_{a^{-1}}, i_1} = \Gamma_a$ and is the required $\theta$. Conversely, if $\theta$ exists, then (a), applied with $G = G' = \Gamma_a$ (note $T \cap \Gamma_a \neq 1$ by \cref{lem:normal form}(b)), shows that $a^{-1} = \lambda(\theta(\ell_a)) = a^{p^k}$, where we may take $0 \leq k < d$. Then $k \neq 0$ since $a^2 \neq 1$, and $a^{p^{2k}} = a$ means $n \mid p^{2k} - 1$, so $d \mid 2k$, as $d$ is the order of $p$ modulo $n$, and hence $2k = d$. The converse is clear. Uniqueness holds since $\theta$ is prescribed on generators; then $\theta^2$ fixes the generators, so $\theta^2 = 1$.
	\end{proof}

	Part (b) extends \cite[Lemma 4.2(a)]{angelone2026chiral}, which treats only the automorphisms of $\Gamma$ induced by involutions of $\AGAL(1, q)$. The condition in (b) says that $-1$ is a power of $p$ modulo $n$; it depends only on $n$ and $p$. When $G = G' = \Gamma_a$, every automorphism of $\Gamma_a$ is in fact induced by conjugation in $\AGAL(1, \F_p(a))$, an identification used by Jones \cite[Section 2]{jones2013paley} for the rotation groups of the generalized Paley maps. We only need the weaker statement (a), which concerns linear parts alone and has a short proof.

\section{Chiral polyhedra \texorpdfstring{$\mathcal{P}(a, b, c)$}{P(a,b,c)} from \texorpdfstring{$\AGL(1, q)$}{AGL(1,q)}} 
	\label{sec:chiral_polyhedra_from_the_affine_group}
	\noindent Throughout this section and the next ones, $q \neq 3$ is an odd prime power\footnote{For $q = 3$, there are no admissible triples!}, and $(a, b, c)$ is an admissible triple. As in our first paper \cite{angelone2026chiral}, we set
	\begin{align*}
		\sigma_2 \defeq \alpha(a, b), \quad \tau \defeq i_c, \quad \sigma_1 \defeq \tau \sigma_2^{-1} = \alpha(-a^{-1}, a^{-1}b + c), \quad \text{and} \quad \Gamma \defeq \ip{\sigma_1, \sigma_2} = \ip{\sigma_2, \tau}.
	\end{align*}
	We keep the notation $n = o(a)$, $K = \F_p(a)$, $d = [K : \F_p]$, $N = |\ip{-1, a}|$, and $g$ from \cref{sec:the_affine_group}. The following theorem collects the results of our first paper that we need, now in the sharper form via \cref{lem:normal form}.

	\begin{theorem}
		\label{thm:chiral}
		Let $q \neq 3$ be an odd prime power and $(a, b, c)$ admissible.
		\begin{enumerate}
			\item $\Gamma$ is the automorphism group of a chiral polyhedron (or the rotation subgroup of a directly regular polyhedron) $\mathcal{P} = \mathcal{P}(a, b, c)$, with distinguished rotations $\sigma_1, \sigma_2$ with respect to a base flag $\Phi$.
			\item $\mathcal{P}$ is of type $\{s, n\}$, where $s \defeq o(-a)$ is $2n$, $n/2$, or $n$, if $n$ is odd, $2 \pmod{4}$, or $0 \pmod{4}$, respectively.
			\item $\Gamma$ is conjugate in $\AGL(1, q)$ to $\Gamma_a \cong \F_p(a) \rtimes \ip{-1, a}$, and $|\Gamma| = p^d N$.
			\item $\mathcal{P}$ is orientable with f-vector $(f_0, f_1, f_2) = (p^d N/n, p^d N/2, p^d N/s)$.
			\item $\Gamma = \AGL(1, q)$ if and only if $n = q - 1$, or $q \equiv 3 \pmod{4}$ and $n = (q - 1)/2$. In this case, $\mathcal{P}$ is chiral, and is of type $\{q - 1, q - 1\}$ and genus $1 + q(q - 5)/4$ if $n = q - 1$ and $q \equiv 1 \pmod{4}$; of type $\{(q - 1)/2, q - 1\}$ and genus $1 + q(q - 7)/4$ if $n = q - 1$ and $q \equiv 3 \pmod{4}$; and of type $\{q - 1, (q - 1)/2\}$ and genus $1 + q(q - 7)/4$ if $n = (q - 1)/2$ and $q \equiv 3 \pmod{4}$.
		\end{enumerate}
	\end{theorem}
	\begin{proof}
		Parts (a) and (b) are \cite[Theorem 4.1(a), (b)]{angelone2026chiral}, where the type is $\{o(-a^{-1}), o(a)\}$, together with \cite[Lemma 3.5, Remark 2]{angelone2026chiral} for the value of $o(-a^{-1}) = o(-a)$. Part (c) is items (a) and (b) of \cref{lem:normal form}, while part (e) is item (c) of that lemma paired with \cite[Theorem 4.3]{angelone2026chiral}. For (d), orientability is shown in \cite{angelone2026chiral}; the polyhedron has $2 |\Gamma|$-many flags, each vertex lying in $2n$ of them, each edge in $4$, and each face in $2s$.
	\end{proof}

	By \cref{lem:rigidity}(a), the polyhedron in part (a) of the above theorem is determined up to isomorphism by $\Gamma$ and the pair $(\sigma_1, \sigma_2)$. Consequently, the parameters $b$ and $c$ don't materialize in any meaningful way, as the next proposition shows.

	\begin{proposition}
		\label{prop:reduction}
		For every admissible $(a, b, c)$, we have $\mathcal{P}(a, b, c) \cong \mathcal{P}(a) \defeq \mathcal{P}(a, 0, 1)$.
	\end{proposition}
	\begin{proof}
		The triple $(a, 0, 1)$ is admissible, with $\sigma_2 = \ell_a$ and $\tau = i_1$. By \cref{lem:normal form}(a), conjugation by $\kappa$ is an isomorphism $\psi \: \Gamma \to \Gamma_a$ mapping $\sigma_2, \tau$ to $\ell_a, i_1$, respectively. By \cref{thm:chiral}(a), $\Gamma$ and $\Gamma_a$ act in class $2_\emptyset$ on (the flag graphs of) $\mathcal{P}(a, b, c)$ and $\mathcal{P}(a)$. In class $2_\emptyset$ with $j = 2$, the conditions of \cref{lem:rigidity}(a) are $\psi(\alpha_{12}) = \alpha'_{12}$ and $\psi(\alpha_{02}) = \alpha'_{02}$, where $\alpha_{12} = \sigma_2^{-1}$ and $\alpha_{02} = \tau$, and these hold. Hence \cref{lem:rigidity}(a) gives an isomorphism of flag graphs, so $\mathcal{P}(a, b, c) \cong \mathcal{P}(a)$.
	\end{proof}

	\begin{remark}
		\label{rem:dual}
		Cross-referencing against remark 1 of \cite{angelone2026chiral}, we see that $\mathcal{P}(a, b, c)^\delta \cong \mathcal{P}(-a, b + ac, c)$, so $\mathcal{P}(a)^\delta \cong \mathcal{P}(-a)$ by \cref{prop:reduction}. In particular, the third case of \cref{thm:chiral}(e) is dual to the second. This is just \cite[Theorem 4.3(c)]{angelone2026chiral}.
	\end{remark}

	\begin{remark}
		\label{rem:maps}
		Some of the polyhedra $\mathcal{P}(a)$ appeared earlier in the literature on chiral polytopes. The facets of the chiral $4$-polytopes with groups $\PGL(2, q)$ and $\PSL(2, q)$ of Leemans, Moerenhout, and O'Reilly-Regueiro are polyhedra $\mathcal{P}(a, 0, \mu) \cong \mathcal{P}(a)$ with $o(a)$ even and $\F_p(a) = \F_q$ (see the proofs of Theorems 4 and 5 of \cite{leemans2017projective}). Those theorems also require that $o(a) \nmid p^e \pm 1$ for all $e < d$, where $d = [\F_p(a) : \F_p]$. If $d$ is even, taking $e = d/2$ shows that condition (iv) of \cref{thm:big3}(a) fails, and if $d$ is odd, it fails trivially. So, by \cref{thm:big3}(a), these facets are chiral. The author and Schulte learned of this after the posting of \cite{angelone2026chiral}.

		There is also an interesting connection to maps that the author discovered in the preparation of this article which was mentioned by an AI agent. As a map, $\mathcal{P}(a)$ is the orientably regular map whose rotation group $\Gamma_a$ has vertex rotation $\ell_a$ and half-turn $i_1$. \cite{jones1978theory} Suppose that $n$ is even. Then $\Gamma_a = \{x \mapsto ux + v \mid \text{$u \in \ip{a}$ and $v \in K$}\}$ acts transitively on $K$, and the stabilizer of $0$ is $\ip{\ell_a}$, which is also the stabilizer of the base vertex $\Phi_0$. Assigning the vertex $\Phi_0 \gamma$ to the point $\gamma^{-1}(0) \in K$ identifies the vertices with the points of $K$, compatibly so with the two actions. The other end of the edge of $\Phi \sigma_2^k$ is $\Phi_0 \tau \sigma_2^k$ (as $\Phi^0$ has the vertex of $\Phi \tau = \Phi^{02}$), which corresponds to $\sigma_2^{-k}(\tau(0)) = a^{-k}$. So the neighbors of $0$ are the elements of $\ip{a}$, in the cyclic order of the powers of $a^{-1}$, and applying the translations gives the neighbors of every point. Thus $\mathcal{P}(a)$ is the Cayley map of the additive group of $K$ with generating set $\ip{a}$, cyclically ordered by powers of $a$ up to mirror image.

		This is the generalized Paley map $M_{|K|}(a)$ of Jones \cite[Section 2]{jones2013paley}. In particular, for $n = q - 1$, $\mathcal{P}(a)$ is the Biggs map of $K_q$ \cite{biggs1971automorphisms,james1985complete}. For $n$ even, the type in \cref{thm:chiral}(b) and the genus are therefore also given in \cite[Lemma 2.4]{jones2013paley}, and the chirality criterion of \cref{thm:big3} below is equivalent to the reflexibility criterion in \cite[Section 2]{jones2013paley}, and, for $n = q - 1$ in \cite{james1985complete}; Jones and James\textendash Jones also determine the isomorphism classes of these maps. If $n$ is odd, then $-a$ has the even order $2n$, and $\mathcal{P}(a) \cong \mathcal{P}(-a)^\delta$ by the previous remark; so $\mathcal{P}(a)$ is dual to a generalized Paley map.
	\end{remark}

	\begin{proposition}
		\label{prop:iso}
		Let $a, a' \in \F_q^* \setminus \{\pm 1\}$. Then $\mathcal{P}(a) \cong \mathcal{P}(a')$ if and only if $a' = a^{p^k}$ or $a' = a^{-p^k}$ for some $k \geq 0$.
	\end{proposition}
	\begin{proof}
		Throughout, $\Gamma_a$ acts on $\mathcal{P}(a)$ in class $2_\emptyset$, with $\alpha_{12} = \sigma_2^{-1} = \ell_a^{-1}$ and $\alpha_{02} = \tau = i_1$ with respect to the base flag $\Phi$ (\cref{thm:chiral}(a)); as in the proof of \cref{prop:reduction}, these two elements are all that \cref{lem:rigidity}(a) asks about, for $j = 2$.

		Suppose first that $a' = a^p$. Conjugation by the field automorphism $\varphi \: x \mapsto x^p$ maps $\alpha(x, y)$ to $\alpha(x^p, y^p)$, so it is an isomorphism $\Gamma_a \to \Gamma_{a^p}$ mapping $\ell_a$ to $\ell_{a^p}$ and fixing $i_1$. By \cref{lem:rigidity}(a), $\mathcal{P}(a) \cong \mathcal{P}(a^p)$, and by induction, $\mathcal{P}(a) \cong \mathcal{P}(a^{p^k})$ for all $k$. Next, suppose that $a' = a^{-1}$, and note that $\Gamma_{a^{-1}} = \ip{\ell_a^{-1}, i_1} = \Gamma_a$. We use the base flag $\Phi^2$ of $\mathcal{P}(a)$ instead of $\Phi$. Since $\Phi^2 \gamma = (\Phi \gamma)^2$, the element mapping $\Phi^2$ to $(\Phi^2)^{02} = \Phi^0$ is the one mapping $\Phi$ to $\Phi^{02}$, namely $\tau = i_1$, and the element mapping $\Phi^2$ to $(\Phi^2)^{12} = \Phi^{212}$ is the one mapping $\Phi$ to $\Phi^{21}$, namely $\sigma_2 = \ell_a$. So, with respect to $\Phi^2$, we have $\alpha_{02} = i_1$ and $\alpha_{12} = \ell_a = \ell_{a^{-1}}^{-1}$, and these are exactly the elements $\alpha_{02}, \alpha_{12}$ of $\Gamma_{a^{-1}}$ acting on $\mathcal{P}(a^{-1})$. By \cref{lem:rigidity}(a), with $\psi = \mathrm{id}$, we get $\mathcal{P}(a) \cong \mathcal{P}(a^{-1})$. Combining the two cases gives one direction.

		Conversely, let $\Psi \: \mathcal{P}(a) \to \mathcal{P}(a')$ be an isomorphism, which we regard as an isomorphism of flag graphs. The flag graphs are connected and bipartite (\cref{thm:chiral}(d)), so each has a unique bipartition, and $\Gamma_a$ is the subgroup of $\Gamma(\mathcal{P}(a))$ preserving it: if $\mathcal{P}(a)$ is chiral, this is all of $\Gamma(\mathcal{P}(a)) = \Gamma_a$, and if it's regular, it is the rotation subgroup $\Gamma_a$. Since $\Psi$ maps one bipartition to the other, conjugation by $\Psi$ is an isomorphism $\psi \: \Gamma_a \to \Gamma_{a'}$ with $\Psi(\Lambda \gamma) = \Psi(\Lambda) \, \psi(\gamma)$. Then $\psi(\ell_a)$ maps $\Psi(\Phi)$ to $\Psi(\Phi^{21}) = \Psi(\Phi)^{21}$. Let $\Phi'$ be the base flag of $\mathcal{P}(a')$. If $\Psi(\Phi) = \Phi' \delta$ with $\delta \in \Gamma_{a'}$, this gives $\psi(\ell_a) = \delta^{-1} \ell_{a'} \delta$. Otherwise, $\Psi(\Phi) = (\Phi')^1 \delta$, and as $(\Phi')^1 \gamma = (\Phi' \gamma)^1$ and $(\Phi')^{121} = ((\Phi')^{12})^1$, we get $\psi(\ell_a) = \delta^{-1} \ell_{a'}^{-1} \delta$. In both cases, $\lambda(\psi(\ell_a)) = (a')^{\pm 1}$. On the other hand, $T \cap \Gamma_a \neq 1$ by \cref{lem:normal form}(b), so \cref{lem:galois}(a) gives $\lambda(\psi(\ell_a)) = a^{p^k}$ for some $k \geq 0$. Hence $(a')^{\pm 1} = a^{p^k}$, as claimed.
	\end{proof}

	For $o(a)$ even, when $\mathcal{P}(a)$ is the generalized Paley map $M_{|K|}(a)$ up to mirror image (\cref{rem:maps}), this is consistent with Jones's result that two generalized Paley maps $M_{|K|}(s)$ and $M_{|K|}(s')$ are isomorphic as oriented maps if and only if $s$ and $s'$ are Galois conjugate \cite[Lemma 2.2]{jones2013paley}. The additional identification of $a$ with $a^{-1}$ comes from forgetting the orientation, since $\mathcal{P}(a^{-1})$ is the mirror image of $\mathcal{P}(a)$.

\section{Non-chiral two-orbit polyhedra from \texorpdfstring{$\AGL(1, q)$}{AGL(1, q)}} 
	\label{sec:non_chiral_two_orbit_polyhedra_from_the_affine_group}
	\noindent Let $\mathcal{P} = \mathcal{P}(a, b, c)$ and $\Gamma = \ip{\sigma_2, \tau}$ as in the previous section. Then $\Gamma$ acts on $\mathcal{P}$ in class $2_\emptyset$, with flag orbits $\Phi \Gamma$ and $\Phi^1 \Gamma$, and $\Phi \sigma_2 = \Phi^{21}$ and $\Phi \tau = \Phi^{02}$. We write $D = \ip{\tau, \sigma_2 \tau \sigma_2^{-1}}$ as in \cref{lem:face group}. \looseness=-1

	\smallskip
	Let $\mathcal{M}^\pi$ be the Petrial of the flag graph of $\mathcal{P}$. Since $\Gamma$ commutes with $r_0, r_1, r_2$, it acts freely on $\mathcal{M}^\pi$, with the same two flag orbits. In $\mathcal{M}^\pi$, the $0$-adjacent flag of $\Phi$ is $\Phi^{02} = \Phi \tau \in \Phi \Gamma$, the $1$- and $2$-adjacencies are those of $\mathcal{P}$ and interchange the orbits, and the $21$-adjacent flag of $\Phi$ is $\Phi^{21} = \Phi \sigma_2$. Hence
	\begin{equation}
		\begin{split}
			 & \text{$\Gamma$ acts on $\mathcal{M}^\pi$ in class $2_0$, with distinguished generators} \\
			 & \text{$\rho_0 = \tau$ and $\alpha_{21} = \sigma_2$ with respect to $\Phi$.}
		\end{split} \tag{\textdagger}\label{dagger}
	\end{equation}

	When the Petrial of $\mathcal{P}$ is a polyhedron (which is not given \textsl{a priori}), we set $\mathcal{Q}_0 = \mathcal{Q}_0(a, b, c) \defeq \mathcal{P}^\pi$ and $\mathcal{Q}_2 = \mathcal{Q}_2(a, b, c) \defeq (\mathcal{P}^\pi)^\delta$, and we write $\mathcal{Q}_0(a) \defeq \mathcal{Q}_0(a, 0, 1)$, and similarly for $\mathcal{Q}_2(a)$.

	\begin{remark}
		\label{rem:Qreduction}
		An isomorphism of flag graphs is also an isomorphism of their Petrials. By \cref{prop:reduction}, the Petrial of $\mathcal{P}(a, b, c)$ is a polyhedron if and only if that of $\mathcal{P}(a)$ is, and then $\mathcal{Q}_0(a, b, c) \cong \mathcal{Q}_0(a)$, and similarly for $\mathcal{Q}_2$. Moreover, by \cref{sub:polyhedra_maniplexes_and_flags}, $\mathcal{Q}_0(a) \cong \mathcal{Q}_0(a')$ if and only if $\mathcal{P}(a) \cong \mathcal{P}(a')$, and the same holds for $\mathcal{Q}_2$, as duality preserves isomorphism. So, by \cref{prop:iso}, $\mathcal{Q}_i(a) \cong \mathcal{Q}_i(a')$ for $i \in \{0, 2\}$ if and only if $a' = a^{\pm p^k}$ for some $k \geq 0$. (Condition \eqref{ast} holds for $a$ if and only if it holds for $a^{\pm p^k}$, since these have the same order, and they lie in $\F_p$ together.)
	\end{remark}

	\begin{theorem}
		\label{thm:big1}
		Let $q \neq 3$ be an odd prime power, let $(a, b, c)$ be admissible with $n = o(a)$ in $\F_q^*$, and let $\mathcal{P} = \mathcal{P}(a, b, c)$ and $\Gamma = \ip{\sigma_2, \tau}$ be as above. Then:
		\begin{enumerate}
			\item The Petrial $\mathcal{P}^\pi$ is a polyhedron if and only if \eqref{ast} holds, that is, $n$ is odd or $a \notin \F_p$.
		\end{enumerate}
		Assume now that \eqref{ast} holds.
		\begin{enumerate}[resume]
			\item If $\mathcal{P}$ is chiral, then $\mathcal{Q}_0$ and $\mathcal{Q}_2$ are two-orbit polyhedra in the classes $2_0$ and $2_2$, respectively, with automorphism group $\Gamma$. With respect to the base flag $\Phi$, the distinguished generators are $\rho_0 = \tau$, $\alpha_{21} = \sigma_2$ for $\mathcal{Q}_0$, and $\rho_2 = \tau$, $\alpha_{01} = \sigma_2$ for $\mathcal{Q}_2$. If $\mathcal{P}$ is regular, then $\mathcal{Q}_0$ and $\mathcal{Q}_2$ are regular.
			\item $\mathcal{Q}_0$ is of type $\{2p, n\}$, and $\mathcal{Q}_2$ is of type $\{n, 2p\}$.
			\item In $\mathcal{Q}_0$, the stabilizers in $\Gamma$ of the base vertex, base edge, and base face are $\ip{\sigma_2} \cong C_n$, $\ip{\tau} \cong C_2$, and $D$ \textup{(}dihedral of order $2p$\textup{)}, respectively.
			\item $\Gamma$ is conjugate in $\AGL(1, q)$ to $\Gamma_a \cong \F_p(a) \rtimes \ip{-1, a}$. Its translation subgroup is $\{t_y \mid y \in g \F_p(a)\}$, and $|\Gamma| = p^d N$, with $N = n$ if $n$ is even, and $N = 2n$ if $n$ is odd. \looseness=-1
			\item $\mathcal{Q}_0$ has f-vector $(f_0, f_1, f_2) = \left(p^d N/n,\, p^d N/2,\, p^{d - 1}N/2\right)$; for $\mathcal{Q}_2$, the entries $f_0$ and $f_2$ are interchanged.
			\item $\mathcal{Q}_0$ and $\mathcal{Q}_2$ are orientable if and only if $n$ is odd. Their Euler characteristic is
			\begin{align*}
				\chi & = \begin{cases}
					         p^{d - 1}(n - pn + 2p),               & \text{if $n$ is odd};  \\
					         \tfrac{1}{2} p^{d - 1} (n - pn + 2p), & \text{if $n$ is even}.
				         \end{cases}
			\end{align*}
			In particular, for $n$ odd the genus is $1 + \tfrac{1}{2}p^{d - 1}((p - 1)n - 2p)$.
		\end{enumerate}
	\end{theorem}
	\begin{proof}
		(a) Suppose that \eqref{ast} holds. As $a \neq \pm 1$, $\sigma_2$ has order $n \geq 3$ (\cref{lem:agl}(a)), and by \cref{lem:face group}, $\tau \sigma_2 \tau \sigma_2^{-1}$ has order $p \geq 3$ and $\ip{\sigma_2} \cap D = 1$. So \cref{prop:hubard}, applied to $(\rho, \alpha) = (\tau, \sigma_2)$, gives a polyhedron $\mathcal{Q}$ of type $\{2p, n\}$ on which $\Gamma$ acts in class $2_0$ with distinguished generators $\rho_0 = \tau$ and $\alpha_{21} = \sigma_2$ with respect to a base flag $\Phi'$. Apply \cref{lem:rigidity}(a) to $\mathcal{M}^\pi$ (by \eqref{dagger}) and the flag graph of $\mathcal{Q}$, with $\psi = \mathrm{id}_\Gamma$ and $j = 2$. Its conditions hold, as $\rho_0 = \rho_0' = \tau$, as $\alpha_{202} = \rho_0$ and $\alpha'_{202} = \rho_0'$ (since $\Lambda^{202} = \Lambda^0$ in every maniplex), and as $\alpha_{12} = \alpha_{12}' = \sigma_2^{-1}$. Hence $\mathcal{M}^\pi$ is isomorphic to the flag graph of $\mathcal{Q}$, so it is polytopal, and $\mathcal{P}^\pi \cong \mathcal{Q}$.

		Conversely, suppose that \eqref{ast} fails. By \cref{lem:face group}, $h \defeq \sigma_2^{n/2}$ is a non-trivial element of $\ip{\sigma_2} \cap D$. Since $\Phi \sigma_2 = \Phi^{21}$ contains $\Phi_0$, the element $h$ fixes the base vertex $\Phi_0$. Let $F$ be the Petrie polygon $\Phi \ip{r_0 r_2, r_1}$ of $\Phi$. By \eqref{eq:aut}, $\tau$ maps $\Phi$ to $\Phi^{02}$ and $\sigma_2 \tau \sigma_2^{-1}$ maps $\Phi$ to $\Phi^{120221} = \Phi^{1021}$, both in $F$; since automorphisms commute with $r_0 r_2$ and $r_1$, every element of $D$ stabilizes $F$, and so does $h$. Hence $\Phi h \in \Phi \Gamma \setminus \{\Phi\}$ contains $\Phi_0$ and lies in $F$. If $\mathcal{P}^\pi$ were a polyhedron, the flags containing both its vertex $\Phi_0$ and its face $F$ would be exactly $\Phi$ and $\Phi^1$, by the diamond condition, and $\Phi^1 \notin \Phi \Gamma$. This is a contradiction.

		\smallskip
		(b) By \cref{sub:polyhedra_maniplexes_and_flags}, $\Gamma(\mathcal{Q}_0) = \Gamma(\mathcal{P})$. If $\mathcal{P}$ is chiral, this is $\Gamma$, which has two flag orbits, and \eqref{dagger} gives the class and the distinguished generators of $\mathcal{Q}_0$. In $\mathcal{Q}_2 = \mathcal{Q}_0^\delta$, the $2$-adjacent flag of $\Phi$ is its $0$-adjacent flag in $\mathcal{Q}_0$, which is $\Phi \tau$, and its $01$-adjacent flag is its $21$-adjacent flag in $\mathcal{Q}_0$, which is $\Phi \sigma_2$. If $\mathcal{P}$ is regular, then $\Gamma(\mathcal{Q}_0) = \Gamma(\mathcal{Q}_2) = \Gamma(\mathcal{P})$ is transitive on flags.

		\smallskip
		(c) By the proof of (a), $\mathcal{Q}_0 \cong \mathcal{Q}$ has type $\{2p, n\}$; dualize for $\mathcal{Q}_2$.

		\smallskip
		(d) This is \cref{lem:stab20}(a), applied to the action \eqref{dagger} of $\Gamma$ on $\mathcal{Q}_0$.

		\smallskip
		(e) This is \cref{lem:normal form}(a),(b).

		\smallskip
		(f) $\mathcal{Q}_0$ has $2|\Gamma|$ flags. By (c), each vertex lies in $2n$ flags, each edge in $4$, and each face in $4p$, and $|\Gamma| = p^d N$ by (e).

		\smallskip
		(g) By \cref{lem:orient}, applied to \eqref{dagger}, and \cref{lem:normal form}(d), $\mathcal{Q}_0$ is orientable if and only if $n$ is odd. Duality preserves orientability and $\chi$. Finally, by (f),
		\begin{align*}
			\chi = f_0 - f_1 + f_2 = p^d N \! \left(\frac{1}{n} - \frac{1}{2} + \frac{1}{2p}\right) = p^{d - 1} N \cdot \frac{2p - pn + n}{2n},
		\end{align*}
		which yields the stated formulas, as $N = 2n$ for $n$ odd and $N = n$ for $n$ even.
	\end{proof}

	By the proof of \cref{thm:big1}(a), \eqref{ast} says precisely that the Petrie polygons of $\mathcal{P}$ never revisit a vertex; if \eqref{ast} fails, the half-turn $\sigma_2^{n/2}$ about a vertex stabilizes a Petrie polygon through it. The entry $2p$ of the Schl\"afli symbols of $\mathcal{Q}_0$ and $\mathcal{Q}_2$ is twice the characteristic of $\F_q$, because the element $\tau \sigma_2 \tau \sigma_2^{-1} = t_{(1 - a)g}$, which is $\rho_0 \alpha_{101}$ in $\mathcal{Q}_0$, is a translation of order $p$ in the stabilizer $D$ of the base face, and it shifts this face by two steps. For $n$ even, the Petrie length $2p$ of the generalized Paley maps was observed by Jones \cite[Lemma 2.4]{jones2013paley}.

	\medskip
	The next theorem treats the case when $\Gamma$ is the full group $\AGL(1, q)$. It is the analogue of \cite[Theorem 4.3]{angelone2026chiral} and of \cref{thm:chiral}(e).

	\begin{theorem}
		\label{thm:big2}
		Let $q = p^l$ be an odd prime power, $q \neq 3$, let $(a, b, c)$ be admissible, and write $\F_q^* = \ip{\omega}$ with $a = \omega^m$, $1 \leq m < q - 1$. Suppose that $\gcd(q - 1, m) = 1$, or that $q \equiv 3 \pmod{4}$ and $\gcd(q - 1, m) = 2$, so that $\Gamma = \AGL(1, q)$ and $\mathcal{P}$ is chiral \textup{(}\cref{thm:chiral}(e)\textup{)}.
		\begin{enumerate}
			\item If $\gcd(q - 1, m) = 1$ and $q$ is not a prime, then $\mathcal{Q}_0$ and $\mathcal{Q}_2$ are two-orbit polyhedra in the classes $2_0$ and $2_2$ with automorphism group $\AGL(1, q)$, of types $\{2p, q - 1\}$ and $\{q - 1, 2p\}$. They are non-orientable; $\mathcal{Q}_0$ has f-vector $\left(q,\, q(q - 1)/2,\, q(q - 1)/2p\right)$, and
			\begin{align*}
				\chi = q - \frac{q(q - 1)}{2} + \frac{q(q - 1)}{2p}.
			\end{align*}
			\item If $\gcd(q - 1, m) = 1$ and $q$ is a prime, then $\mathcal{P}^\pi$ is not a polyhedron.
			\item If $q \equiv 3 \pmod{4}$ and $\gcd(q - 1, m) = 2$, then $\mathcal{Q}_0$ and $\mathcal{Q}_2$ are two-orbit polyhedra in the classes $2_0$ and $2_2$ with automorphism group $\AGL(1, q)$, of types $\{2p, (q - 1)/2\}$ and $\{(q - 1)/2, 2p\}$. They are orientable; $\mathcal{Q}_0$ has f-vector $\left(2q,\, q(q - 1)/2,\, q(q-1)/2p\right)$, and the genus is
			\begin{align*}
				1 - q + \frac{q(q - 1)(p - 1)}{4p}.
			\end{align*}
			If $q = p$ is a prime, the genus equals $(p - 1)(p - 5)/4$.
		\end{enumerate}
	\end{theorem}
	\begin{proof}
		The order of $a$ is $n = (q - 1)/\gcd(q - 1, m)$. In cases (a) and (b), $n = q - 1$ is even and $a$ generates $\F_q^*$, so $a \in \F_p$ if and only if $q = p$; hence \eqref{ast} holds exactly in case (a). In case (c), $n = (q - 1)/2$ is odd, so \eqref{ast} holds. In cases (a) and (c), $|\Gamma| = p^d N = q(q - 1)$. All claims now follow from \cref{thm:big1}. For the genus in (c), use $\chi = 2q - \frac{q(q - 1)}{2} + \frac{q(q - 1)}{2p}$ and that the genus is $1 - \frac{\chi}{2}$.
	\end{proof}

	In case (a), $\mathcal{P}$ is the Biggs map of $K_q$ (\cref{rem:maps}), and $\mathcal{Q}_0$ is its Petrie dual, a non-orientable embedding of $K_q$; these Petrie duals are the non-orientable edge-transitive embeddings of $K_q$ that are not regular \cite[Theorem 1.5]{jones2021complete}, and Jones lists their type and Euler characteristic \cite[Section 5]{jones2021complete}. \Cref{thm:big2}(a),(b) show that they are polyhedra exactly when $q$ is not a prime.

\section{Chirality and regularity} 
	\label{sec:chirality_and_regularity}
	\noindent In \cite[Theorem~4.4]{angelone2026chiral}, we showed that some polyhedra $\mathcal{P}(a, b, c)$ in our construction are regular, and remarked that a general criterion for chirality seemed difficult to establish. For the polyhedra $\mathcal{P}(a, b, c)$ themselves, it turns out that such a criterion can be read off from the literature on maps. For $o(a)$ even, $\mathcal{P}(a)$ is a generalized Paley map (\cref{rem:maps}), and Jones determined exactly which of these maps are reflexible \cite[Section 2]{jones2013paley}; the case of $o(a)$ odd then follows by duality (\cref{rem:jones} below). The next theorem states this criterion, and, more to the point for us, shows that the very same condition decides whether $\mathcal{Q}_0$ and $\mathcal{Q}_2$ are regular. Another proof was very recently found by Shen in \cite{shen2026chiral}, though Shen's work does not discuss $\mathcal{Q}_0$ nor $\mathcal{Q}_2$. Our proof, via \cref{lem:galois}, is independent of Jones's, and it treats all three families at once.

	\begin{theorem}
		\label{thm:big3}
		Let $q \neq 3$ be an odd prime power, and let $(a, b, c)$ be admissible with $n = o(a)$ and $d = [\F_p(a) : \F_p]$.
		\begin{enumerate}
			\item The following are equivalent:
			\begin{enumerate}[label=(\roman*)]
				\item $\mathcal{P}(a, b, c)$ is regular.
				\item $\Gamma = \ip{\sigma_2, \tau}$ admits an involutory automorphism $\theta$ with $\theta(\sigma_2) = \sigma_2^{-1}$ and $\theta(\tau) = \tau$.
				\item $a^{-1} = a^{p^k}$ for some $k \geq 0$; that is, $-1$ is a power of $p$ modulo $n$.
				\item $d$ is even, and $n \mid p^{d/2} + 1$.
			\end{enumerate}
			If \eqref{ast} holds, these are also equivalent to each of the following:
			\begin{enumerate}[label=(\roman*), resume]
				\item $\mathcal{Q}_0(a, b, c)$ is regular.
				\item $\mathcal{Q}_2(a, b, c)$ is regular.
			\end{enumerate}

			\item Consequently, if $d$ is odd, or if $d$ is even and $n \centernot\mid p^{d/2} + 1$, then $\mathcal{P}(a, b, c)$ is chiral, and (under \eqref{ast}), $\mathcal{Q}_0(a, b, c)$ and $\mathcal{Q}_2(a, b, c)$ are two-orbit polyhedra in the classes $2_0$ and $2_2$, respectively. \looseness=-1
			\item If the conditions of (a) hold (so that $d$ is even, $a \not\in \F_p$, and \eqref{ast} holds), then
			\begin{align*}
				\Gamma(\mathcal{P}(a)) = \Gamma(\mathcal{Q}_0(a)) = \Gamma(\mathcal{Q}_2(a)),
			\end{align*}
			and each is isomorphic to $\Gamma_a \rtimes \ip{\phi} \leq \AGAL(1, \F_p(a))$, where $\phi$ is the (power of the) Frobenius map defined by $\phi(x) = x^{p^{d/2}}$; for $\mathcal{P}(a)$, the distinguished generators are $\rho_0 = i_1 \phi$, $\rho_1 = \ell_a \phi$, and $\rho_2 = \phi$.
		\end{enumerate}
	\end{theorem}
	\begin{proof}
		(a) Since $\Gamma = \ip{\sigma_1, \sigma_2}$ with $\sigma_1 \sigma_2 = \tau$ (\cref{thm:chiral}(a)), the equivalence of (i) and (ii) is just the chirality criterion of \cref{sub:regular_and_chiral_polyhedra}. The equivalence of (ii), (iii), and (iv) is \cref{lem:galois}(b). Now assume \eqref{ast}. By the proof of \cref{thm:big1}(a), $\mathcal{Q}_0$ is isomorphic to Hubard's polyhedron of \cref{prop:hubard} for $(\rho, \alpha) = (\tau, \sigma_2)$, and that polyhedron is regular if and only if $\Gamma$ has an automorphism fixing $\tau$ and inverting $\sigma_2$. By the uniqueness in \cref{lem:galois}(b), such an automorphism is automatically involutory, so this is (ii). Finally, $\Gamma(\mathcal{Q}_2) = \Gamma(\mathcal{Q}_0)$, so (v) and (vi) are equivalent.

		\smallskip
		(b) This is a restatement of (a), together with \cref{thm:big1}(b) for the classes of $\mathcal{Q}_0, \mathcal{Q}_2$.

		\smallskip
		(c) By \cref{sub:polyhedra_maniplexes_and_flags}, taking Petrials and duals doesn't change the automorphism group, so the three polyhedra have the same group. Since $\mathcal{P}(a)$ is directly regular with rotation subgroup $\Gamma_a$, its automorphism group is $\Gamma_a \cup \Gamma_a \rho_2$, and conjugation by $\rho_2$ fixes $\tau = \rho_0 \rho_2$ and inverts $\sigma_2 = \rho_1 \rho_2$. By the uniqueness in \cref{lem:galois}(b), it acts on $\Gamma_a$ as conjugation by $\phi$. We regard $\Gamma_a$ as a group of permutations of $K = \F_p(a)$ (faithfully, since an affine map is determined by the images of $0$ and $1$). On $K$, $\phi$ is an involution, as $d \geq 2$, and it isn't affine, since it fixes $0$ and $1$ but isn't the identity; so $\phi \notin \Gamma_a$, and $\Gamma_a \cup \Gamma_a \phi = \Gamma_a \rtimes \ip{\phi}$. Since $\rho_2$ and $\phi$ are involutions inducing the same automorphism of $\Gamma_a$, the map $\gamma \rho_2^\varepsilon \mapsto \gamma \phi^\varepsilon$ ($\gamma \in \Gamma_a$, $\varepsilon \in \{0, 1\}$) is an isomorphism $\Gamma(\mathcal{P}(a)) \to \Gamma_a \rtimes \ip{\phi}$, and it maps $\rho_0 = \tau \rho_2$ and $\rho_1 = \sigma_2 \rho_2$ to $i_1 \phi$ and $\ell_a \phi$, respectively.
	\end{proof}

	\begin{remark}[The criterion for $\mathcal{P}(a)$, via Jones]
		\label{rem:jones}
		For the polyhedra $\mathcal{P}(a, b, c)$, the equivalence of (i) and (iii) in \cref{thm:big3}(a) also follows from \cite{jones2013paley}, as we now explain. By \cref{prop:reduction}, we may take $\mathcal{P} = \mathcal{P}(a)$, and a chiral or directly regular polyhedron is regular exactly when it's reflexible (as a map), that is, isomorphic to its mirror image.

		Suppose first that $n = o(a)$ is even. By \cref{rem:maps}, $\mathcal{P}(a)$ is, up to mirror image, the generalized Paley map $M_{|K|}(a)$, where $K = \F_p(a)$ (so that the generating set $\ip{a}$ spans $K$, as Jones requires). The mirror image of $M_{|K|}(a)$ is $M_{|K|}(a^{-1})$, and two generalized Paley maps $M_{|K|}(s)$ and $M_{|K|}(s')$ are isomorphic if and only if $s$ and $s'$ are Galois conjugate \cite[Lemma 2.2]{jones2013paley}. So $M_{|K|}(a)$ is reflexible if and only if $a^{-1} = a^{p^k}$ for some $k$, as Jones observes \cite[Section 2]{jones2013paley}; this is (iii).

		Now suppose that $n$ is odd. By \cref{rem:dual}, $\mathcal{P}(a) \cong \mathcal{P}(-a)^\delta$, where $-a$ has the even order $2n$, and a polyhedron is regular if and only if its dual is. As $p^k$ is odd, $(-a)^{p^k} = -a^{p^k}$, and of course $(-a)^{-1} = -a^{-1}$; so condition (iii) for $-a$ is literally the same as condition (iii) for $a$, and the even case applies to $-a$.

		This argument doesn't apply directly to $\mathcal{Q}_0$ and $\mathcal{Q}_2$, which are not chiral or directly regular; for those, we need \cref{prop:hubard}, together with the identification of Hubard's polyhedron with the Petrial in \cref{thm:big1}(a).
	\end{remark}

	To see that \cref{thm:big3} recovers \cite[Theorems 4.3(a) and 4.4]{angelone2026chiral}, note that if $\Gamma = \AGL(1, q)$, then $d = l$, and either $n = q - 1 > p^{l/2} + 1$, or $n = (q - 1)/2$ with $l$ odd, so (iv) fails. For $n = q - 1$, this is the theorem of James and Jones that the Biggs maps of $K_q$ are reflexible only for $q \leq 4$ \cite{james1985complete}. Part (c) pushes \cite[Theorem 4.4(c)]{angelone2026chiral} further, but in the normal form of this paper.

\section{Classification in rank 3} 
	\label{sec:classification_in_rank_3}
	\noindent We'll now show that the polyhedra of \cref{sec:chiral_polyhedra_from_the_affine_group,sec:non_chiral_two_orbit_polyhedra_from_the_affine_group}, together with the polyhedra $\mathcal{R}_p$ below, are all of the polyhedra with at most two flag orbits that arise from $\AGL(1, q)$. We begin with the facts from \cite[Theorem 4.5]{angelone2026chiral} that we need.

	\begin{lemma}
		\label{lem:nonreg}
		Let $q$ be an odd prime power.
		\begin{enumerate}
			\item No regular polyhedron has automorphism group isomorphic to a subgroup of $\AGL(1, q)$.
			\item Let $\Gamma \leq \AGL(1, q)$ be generated by elements $\sigma_1, \sigma_2$ of order at least $3$ such that $\tau \defeq \sigma_1 \sigma_2$ is an involution. Then neither $\sigma_1$ nor $\sigma_2$ is a translation; in particular, $o(\sigma_1)$ and $o(\sigma_2)$ divide $q - 1$.
		\end{enumerate}
	\end{lemma}
	\begin{proof}
		Part (a) is \cite[Theorem 4.5(a)]{angelone2026chiral}. Part (b) is shown in the proof of \cite[Theorem 4.5(c)]{angelone2026chiral} for chiral polyhedra, but the argument only uses the hypotheses above, so we repeat it here. By \cref{lem:agl}(b), $\tau = i_c$ for some $c$. If $\sigma_2 = t_b$, then $\sigma_1 = \tau \sigma_2^{-1} = i_{c + b}$ is an involution, a contradiction; similarly, $\sigma_1 = t_b$ would make $\sigma_2 = \sigma_1^{-1} \tau = i_{c - b}$ an involution. The last claim follows from \cref{lem:agl}(a).
	\end{proof}

	The next two lemmas recognize $\mathcal{P}(a, b, c)$ and $\mathcal{Q}_0(a, b, c)$ among all polyhedra with a free two-orbit action of a subgroup of $\AGL(1, q)$.

	\begin{lemma}
		\label{lem:recog-chiral}
		Let $\Gamma \leq \AGL(1, q)$ act freely in class $2_\emptyset$ on a polyhedron $\mathcal{P}'$, with distinguished rotations $\sigma_1 = \alpha_{10}$ and $\sigma_2 = \alpha_{21}$. Then $\tau \defeq \sigma_1 \sigma_2 = i_c$ and $\sigma_2 = \alpha(a, b)$ for an admissible triple $(a, b, c)$, we have $\Gamma = \ip{\sigma_2, \tau}$, and $\mathcal{P}' \cong \mathcal{P}(a, b, c)$.
	\end{lemma}
	\begin{proof}
		The orders of $\sigma_1$ and $\sigma_2$ are the number of edges of the base face and the valency of the base vertex, so they're at least $3$, and $\tau = \alpha_{02}$ is an involution, so $\tau = i_c$ by \cref{lem:agl}(b). Write $\sigma_2 = \alpha(a, b)$. Then $a \neq 1$ by \cref{lem:nonreg}(b), and $a \neq -1$ since $\sigma_2$ isn't an involution. An element of $\ip{\sigma_1} \cap \ip{\sigma_2}$ fixes the base face and the base vertex, so it maps the base flag $\Phi$ either to $\Phi$ or to $\Phi^1 \notin \Phi \Gamma$; hence $\ip{\sigma_1} \cap \ip{\sigma_2} = 1$. This forces $c \neq 2b/(1 - a)$ \cite[Section 4]{angelone2026chiral}, for otherwise $\sigma_1$ and $\sigma_2$ both fix $c/2$, and, as an element fixing $c/2$ is determined by its linear part, $\sigma_1^2 = \sigma_2^{-2} \neq 1$. Thus $(a, b, c)$ is admissible. By \cref{thm:chiral}(a), $\Gamma$ acts on $\mathcal{P}(a, b, c)$ in class $2_\emptyset$ with distinguished rotations $\sigma_1, \sigma_2$, and \cref{lem:rigidity}(a), with $\psi = \mathrm{id}_\Gamma$ and $j = 2$, gives $\mathcal{P}' \cong \mathcal{P}(a, b, c)$.
	\end{proof}

	\begin{lemma}
		\label{lem:recog-20}
		Let $\Gamma \leq \AGL(1, q)$ act freely in class $2_0$ on a polyhedron $\mathcal{Q}'$, with distinguished generators $\rho_0$ and $\alpha_{21}$. Then $\rho_0 = i_c$ and $\alpha_{21} = \alpha(a, b)$ for an admissible triple $(a, b, c)$ satisfying \eqref{ast}, we have $\Gamma = \ip{\sigma_2, \tau}$ for $\sigma_2 \defeq \alpha_{21}$ and $\tau \defeq \rho_0$, and $\mathcal{Q}' \cong \mathcal{Q}_0(a, b, c)$.
	\end{lemma}
	\begin{proof}
		Let $\{s, t\}$ be the type of $\mathcal{Q}'$. By \cref{lem:stab20}, $\Gamma = \ip{\rho_0, \alpha_{21}}$, the stabilizer of the base vertex is $\ip{\alpha_{21}}$, of order $t \geq 3$, the stabilizer of the base face is $D' \defeq \ip{\rho_0,\, \alpha_{21} \, \rho_0 \, \alpha_{21}^{-1}}$, of order $s \geq 3$, and $\ip{\alpha_{21}} \cap D' = 1$. Write $\rho_0 = i_c$ (\cref{lem:agl}(b)) and $\alpha_{21} = \alpha(a, b)$. As $t \geq 3$, we have $a \neq -1$. If $a = 1$, then $\alpha_{21} = t_b$ with $b \neq 0$, and $D' = \ip{i_c, i_{c + 2b}}$ contains $i_c i_{c + 2b} = t_{-2b} = \alpha_{21}^{-2} \neq 1$, a contradiction. If $c = 2b/(1 - a)$, then $\alpha_{21} \, \rho_0 \, \alpha_{21}^{-1} = i_{ac + 2b} = i_c = \rho_0$, so $|D'| = 2 < s$. Hence $(a, b, c)$ is admissible, and $D' = D$ in the notation of \cref{lem:face group}, so $\ip{\sigma_2} \cap D = 1$ is exactly condition \eqref{ast}. By \cref{thm:big1}(a) and \eqref{dagger}, $\Gamma$ acts on the polyhedron $\mathcal{Q}_0(a, b, c)$ in class $2_0$ with $\rho_0 = \tau$ and $\alpha_{21} = \sigma_2$, and \cref{lem:rigidity}(a), with $\psi = \mathrm{id}_\Gamma$ and $j = 2$, gives $\mathcal{Q}' \cong \mathcal{Q}_0(a, b, c)$.
	\end{proof}

	The next theorem, which complements \cite[Theorem 4.5]{angelone2026chiral}, shows that our construction captures all of the two-orbit polyhedra whose groups are subgroups of $\AGL(1, q)$.

	\begin{theorem}
		\label{thm:big4}
		Let $q$ be an odd prime power, and let $\mathcal{Q}$ be a two-orbit polyhedron whose automorphism group is isomorphic to a subgroup of $\AGL(1, q)$.
		\begin{enumerate}
			\item $\mathcal{Q}$ belongs to one of the classes $2_\emptyset$, $2_0$, or $2_2$.
			\item If $\mathcal{Q}$ is in $2_\emptyset$, then $\mathcal{Q} \cong \mathcal{P}(a, b, c)$ for an admissible triple $(a, b, c)$.
			\item If $\mathcal{Q}$ is in $2_0$ \textup{(}resp., $2_2$\textup{)}, then $\mathcal{Q} \cong \mathcal{Q}_0(a, b, c)$ \textup{(}resp., $\mathcal{Q}_2(a, b, c)$\textup{)} for an admissible triple satisfying \eqref{ast} with $\mathcal{P}(a, b, c)$ chiral. In particular, $\mathcal{Q}$ has type $\{2p, n\}$ \textup{(}resp., $\{n, 2p\}$\textup{)} for some divisor $n \geq 3$ of $q - 1$.
		\end{enumerate}
	\end{theorem}
	\begin{proof}
		We identify $\Gamma \defeq \Gamma(\mathcal{Q})$ with a subgroup of $\AGL(1, q)$, and let $2_I$ be the class of $\mathcal{Q}$ and $\Phi$ a base flag.

		\smallskip
		(a) If $I = \{0, 2\}$, then $\rho_0$ and $\rho_2$ are distinct, as $\Phi^0 \neq \Phi^2$, and they commute, as $\Phi \rho_0 \rho_2 = \Phi^{20} = \Phi^{02} = \Phi \rho_2 \rho_0$; this contradicts \cref{lem:agl}(b). The class $2_{12}$ is dual to $2_{01}$, and duality preserves the automorphism group, so it remains to rule out $I = \{0, 1\}$ and $I = \{1\}$. By \cref{sub:two_orbit_polyhedra} (with $j = 2$, respectively $j = 0$), $\Gamma$ is then generated by three involutions, namely $\rho_0, \rho_1, \alpha_{212}$, respectively $\rho_1, \alpha_{010}, \alpha_{20} = \alpha_{02}$. By \cref{lem:agl}(b),(d), these are $i_{w_1}, i_{w_2}, i_{w_3}$, with $\Gamma = D(W)$, where $W$ is the affine span of $w_1, w_2, w_3$. In both cases $1 \in I$ and $2 \notin I$, so $\rho_1$ and $\alpha_{212}$ are involutions in $\Gamma$ mapping $\Phi$ to $\Phi^1$ and to $\Phi^{212}$, which contain $\Phi_0$; hence both fix $\Phi_0$. They're distinct, since otherwise $\Phi^{1212} = \Phi$ and $\Phi_0$ would have valency at most $2$. So $\dim W \geq 1$. \looseness=-1

		If $\dim W = 1$, then $\ip{\rho_1, \alpha_{212}} = D(W) = \Gamma$ by \cref{lem:agl}(d), so $\Gamma$ fixes $\Phi_0$. As $2 \notin I$, every flag is of the form $\Phi \gamma$ or $\Phi^2 \gamma$ with $\gamma \in \Gamma$, and all of these contain $\Phi_0$. Thus $\mathcal{Q}$ would have only one vertex, which is impossible.

		If $\dim W = 2$, then $w_1, w_2, w_3$ form an affine basis of $W$, so by \cref{lem:agl}(d), every permutation of the three generators extends to an automorphism $\theta$ of $\Gamma$. For $I = \{0, 1\}$ and $j = 2$, take $\theta$ fixing $\rho_0 = \alpha_{202}$ and interchanging $\rho_1$ and $\alpha_{212}$. For $I = \{1\}$ and $j = 0$, take $\theta$ interchanging $\rho_1$ and $\alpha_{010}$ and fixing the involution $\alpha_{02} = \alpha_{20}$. In both cases, $\theta$ contradicts \cref{lem:rigidity}(b). \looseness=-1

		\smallskip
		(b) This is \cref{lem:recog-chiral}, applied to $\Gamma$ acting on $\mathcal{Q}$.

		\smallskip
		(c) By duality, it suffices to treat the class $2_0$. By \cref{lem:recog-20}, $\mathcal{Q} \cong \mathcal{Q}_0(a, b, c)$ for an admissible triple satisfying \eqref{ast}. Since $\mathcal{Q}$ is a two-orbit polyhedron, so is $\mathcal{Q}_0(a, b, c)$, and therefore $\mathcal{P}(a, b, c)$ is chiral by \cref{thm:big1}(b). The type follows from \cref{thm:big1}(c).
	\end{proof}

	So the classes $2_1$, $2_{01}$, $2_{12}$, and $2_{02}$, whose groups are generated by involutions, can't arise from $\AGL(1, q)$, because their groups would be groups $D(W)$, which contain no commuting involutions (ruling out $2_{02}$), and which are otherwise either too small or too symmetric. When $\dim W = 2$, the automorphism $\theta$ in the proof of \cref{thm:big4}(a), together with \cref{lem:rigidity}(a), shows that a maniplex on which $D(W)$ acts in class $2_{01}$ or $2_1$ is regular. In class $2_{01}$ this really happens for polyhedra, as we'll now show, while in class $2_1$ it doesn't (\cref{prop:regular}(b)).

	\smallskip
	Let $V = \F_p^2$ with standard basis $e_1, e_2$, and let $\Lambda_p$ be the group of affine maps $x \mapsto Mx + v$ of $V$ with $v \in V$ and $M \in \ip{-\mathrm{Id}, S}$, where $S$ interchanges the two coordinates; thus $\Lambda_p \cong \F_p^2 \rtimes C_2^2$ has order $4p^2$. Let
	\begin{align*}
		\rho_0 \: x \mapsto -x, \qquad \rho_1 \: x \mapsto -x + 2e_1, \qquad \rho_2 \: x \mapsto Sx.
	\end{align*}
	Recall that a \emph{string C-group} of rank $3$ is a group generated by involutions $\rho_0, \rho_1, \rho_2$ with $\rho_0 \rho_2 = \rho_2 \rho_0$ and $\ip{\rho_0, \rho_1} \cap \ip{\rho_1, \rho_2} = \ip{\rho_1}$; these are exactly the automorphism groups of regular polyhedra with their distinguished generators, and the stabilizers of the base vertex, edge, and face are $\ip{\rho_1, \rho_2}$, $\ip{\rho_0, \rho_2}$, and $\ip{\rho_0, \rho_1}$ \cite[Section 2E]{mcmullen2002abstract}.

	\begin{proposition}
		\label{prop:regular}
		Let $q = p^l \neq 3$ be an odd prime power.
		\begin{enumerate}
			\item $(\Lambda_p, \{\rho_0, \rho_1, \rho_2\})$ is a string C-group; that is, it is the automorphism group, with its distinguished generators, of a regular polyhedron $\mathcal{R}_p$ of type $\{p, 2p\}$, with f-vector $(p, p^2, 2p)$. It is orientable of genus $(p - 1)(p - 2)/2$. The edge graph of its dual $\mathcal{R}_p^\delta$ is the complete bipartite graph $K_{p, p}$, and the Petrial of $\mathcal{R}_p$ is not a polyhedron.
			\item Let $\mathcal{R}$ be a regular polyhedron such that $\Gamma(\mathcal{R})$ has a subgroup $\Gamma$ of index $2$ isomorphic to a subgroup of $\AGL(1, q)$, and let $2_I$ be the class in which $\Gamma$ acts on $\mathcal{R}$. Then $I \in \left\{\emptyset, \{0\}, \{2\}, \{0, 1\}, \{1, 2\}\right\}$, and:
			\begin{enumerate}[label=(\roman*)]
				\item if $I = \emptyset$, then $\mathcal{R} \cong \mathcal{P}(a)$;
				\item if $I = \{0\}$ \textup{(}resp., $\{2\}$\textup{)}, then $\mathcal{R} \cong \mathcal{Q}_0(a)$ \textup{(}resp., $\mathcal{Q}_2(a)$\textup{)};
				\item if $I = \{0, 1\}$ \textup{(}resp., $\{1, 2\}$\textup{)}, then $q$ is not prime and $\mathcal{R} \cong \mathcal{R}_p$ \textup{(}resp., $\mathcal{R}_p^\delta$\textup{)};
			\end{enumerate}
			where, in (i) and (ii), $a \in \F_q^* \setminus \{\pm 1\}$ is such that $-1$ is a power of $p$ modulo $o(a)$.
			\item Conversely, the polyhedra in \textup{(i)}\textendash \textup{(iii)} are regular and have subgroups of index $2$ isomorphic to subgroups of $\AGL(1, q)$, acting in the stated classes; for \textup{(iii)}, this requires $q$ not prime. \looseness=-1
		\end{enumerate}
	\end{proposition}
	\begin{proof}
		(a) The $\rho_i$ are involutions, and $\rho_0 \rho_2 = \rho_2 \rho_0 \: x \mapsto -Sx$. Since $\rho_0 \rho_1 \: x \mapsto x - 2e_1$ and $\rho_2 \rho_0 \rho_1 \rho_2 \: x \mapsto x - 2e_2$ are translations generating $V$, the $\rho_i$ generate $\Lambda_p$. The element $\rho_0 \rho_1$ has order $p$, and $\rho_1 \rho_2 \: x \mapsto -Sx + 2e_1$ isn't a translation, while its square $x \mapsto x + 2e_1 - 2e_2$ is a translation of order $p$; so $\rho_1 \rho_2$ has order $2p$. As in \cref{lem:agl}(d), $\ip{\rho_0, \rho_1}$ consists of the maps $x \mapsto -x + u$ with $u \in U_0 \defeq \F_p e_1$ and the translations by elements of $U_0$. Similarly, $\ip{\rho_1, \rho_2} = D_1 \cup D_1 \rho_2$, where $D_1 \defeq \ip{\rho_1, \rho_2 \rho_1 \rho_2}$ consists of the maps $x \mapsto -x + u$ with $u$ on the affine line $U_1$ through $2e_1$ and $2e_2$, together with the translations by elements of its direction $\F_p (e_1 - e_2)$. The elements of $D_1 \rho_2$ have linear part $\pm S \neq \pm \mathrm{Id}$, so
		\begin{align*}
			\ip{\rho_0, \rho_1} \cap \ip{\rho_1, \rho_2} = \ip{\rho_0, \rho_1} \cap D_1 = \{1, \rho_1\},
		\end{align*}
		as $U_0 \cap U_1 = \{2e_1\}$ and the directions $e_1$ and $e_1 - e_2$ are independent. Hence $\Lambda_p$ is a string C-group \cite[Proposition 2E16]{mcmullen2002abstract}, of type $\{p, 2p\}$, and its f-vector is $(|\Lambda_p|/4p,\, |\Lambda_p|/4,\, |\Lambda_p|/2p) = (p, p^2, 2p)$. The homomorphism $\Lambda_p \to \{\pm 1\}$ sending $x \mapsto Mx + v$ to $\eta(M)$, where $\eta(-\mathrm{Id}) = \eta(S) = -1$, maps each $\rho_i$ to $-1$, so the flag graph is bipartite and $\mathcal{R}_p$ is orientable, of Euler characteristic $3p - p^2$ and genus $(p - 1)(p - 2)/2$.

		The face stabilizer $\ip{\rho_0, \rho_1}$ is the stabilizer in $\Lambda_p$ of the line $U_0$, and the stabilizer of the base edge is $\ip{\rho_0, \rho_2} = \{\pm \mathrm{Id}, \pm S\}$, the stabilizer of the point $0$. Assigning to the face $\Phi_2 \gamma$ the line $\gamma^{-1}(U_0)$, and to the edge $\Phi_1 \gamma$ the point $\gamma^{-1}(0)$, identifies the faces with the $2p$ lines of $V$ parallel to $e_1$ or $e_2$, and the edges with the $p^2$ points of $V$. The two faces containing the base edge correspond to $U_0$ and $\rho_2^{-1}(U_0) = \F_p e_2$, which pass through $0$; applying $\Lambda_p$, the two faces containing an edge correspond to the two lines through its point. The vertices and edges of $\mathcal{R}_p^\delta$ are the faces and edges of $\mathcal{R}_p$. Hence two vertices of $\mathcal{R}_p^\delta$ are joined by an edge if and only if the corresponding lines have different directions, and then by exactly one edge; that is, the edge graph of $\mathcal{R}_p^\delta$ is $K_{p, p}$.

		Finally, let $D(V) \defeq \ip{\rho_0, \rho_1, \rho_2 \rho_1 \rho_2} = \{x \mapsto \pm x + v \mid v \in V\}$, of index $2$ in $\Lambda_p$, which acts on $\mathcal{R}_p$ in class $2_{01}$. If the Petrial of $\mathcal{R}_p$ were a polyhedron, then $D(V)$ would act on it in class $2_1$, as $\Phi^{02} = \Phi \rho_0 \rho_2$ and $\rho_0 \rho_2 \notin D(V)$; this is impossible by the case $I = \{1\}$ in (b) below, since $D(V)$ is isomorphic to a subgroup of $\AGL(1, p^2)$ by \cref{lem:agl}(d).

		\smallskip
		(b) Let $\varepsilon \: \Gamma(\mathcal{R}) \to \Z_2$ be the homomorphism with kernel $\Gamma$; then $I = \{i \mid \varepsilon(\rho_i) = 0\}$, where $\rho_0, \rho_1, \rho_2$ are the distinguished generators of $\Gamma(\mathcal{R})$, and $\mathcal{R}$ has type $\{s, t\}$ with $s = o(\rho_0 \rho_1)$ and $t = o(\rho_1 \rho_2)$. We identify $\Gamma$ with a subgroup of $\AGL(1, q)$. If $I \supseteq \{0, 2\}$, then $\rho_0, \rho_2 \in \Gamma$ are distinct commuting involutions, contradicting \cref{lem:agl}(b).

		Let $I = \emptyset$, so that $\Gamma = \Gamma^+(\mathcal{R})$ acts in class $2_\emptyset$ with distinguished rotations $\rho_0 \rho_1$ and $\rho_1 \rho_2$. By \cref{lem:recog-chiral} and \cref{prop:reduction}, $\mathcal{R} \cong \mathcal{P}(a)$, and $-1$ is a power of $p$ modulo $o(a)$ by \cref{thm:big3}(a).

		Let $I = \{0\}$. The distinguished generators of $\Gamma$ are $\rho_0$ and $\alpha_{21} = \rho_1 \rho_2$. By \cref{lem:recog-20}, $\mathcal{R} \cong \mathcal{Q}_0(a, b, c)$ for an admissible triple satisfying \eqref{ast}. As $\mathcal{R}$ is regular, $\mathcal{P}(a, b, c)$ is regular by \cref{thm:big1}(b). Hence $\mathcal{R} \cong \mathcal{Q}_0(a)$ by \cref{rem:Qreduction}, and $-1$ is a power of $p$ modulo $o(a)$ by \cref{thm:big3}(a). The case $I = \{2\}$ follows by duality.

		Let $I = \{1\}$. Then $\Gamma$ is generated by its distinguished generators with $j = 0$ (\cref{sub:two_orbit_polyhedra}), which are the involutions $\rho_1$, $\alpha_{010} = \rho_0 \rho_1 \rho_0$, and $\alpha_{20} = \rho_0 \rho_2$ (by \eqref{eq:aut}); so $\Gamma = D(W)$ with $\dim W \leq 2$ by \cref{lem:agl}(b),(d), and $|\Gamma(\mathcal{R})| = 2 |\Gamma| \leq 4p^2$. Now $(\rho_0 \rho_1)^2 = (\rho_0 \rho_1 \rho_0) \rho_1 \in \Gamma$ is a product of two involutions of $D(W)$, hence a translation, and it's non-trivial as $s \geq 3$; so it has order $p$. If $\rho_0 \rho_1$ had order $p$, then $\rho_0 \rho_1 = ((\rho_0 \rho_1)^2)^{(p + 1)/2} \in \Gamma$, contradicting $\varepsilon(\rho_0 \rho_1) = 1$; hence $s = 2p$. In the same way, $(\rho_1 \rho_2)^2 = \rho_1 (\rho_2 \rho_1 \rho_2) \in \Gamma$ gives $t = 2p$. By the intersection property, $\ip{\rho_0, \rho_1} \cap \ip{\rho_1, \rho_2} = \ip{\rho_1}$, so $|\Gamma(\mathcal{R})| \geq |\ip{\rho_0, \rho_1}| \, |\ip{\rho_1, \rho_2}| / 2 = 8p^2$, a contradiction.

		Let $I = \{0, 1\}$. Then $\Gamma = \ip{\rho_0, \rho_1, \rho_2 \rho_1 \rho_2}$, as these are its distinguished generators with $j = 2$ (\cref{sub:two_orbit_polyhedra}), so $\Gamma = D(W)$ with $\rho_0 = i_{w_0}$, $\rho_1 = i_{w_1}$, $\rho_2 \rho_1 \rho_2 = i_{w_2}$, and $W$ the affine span of $w_0, w_1, w_2$. As $\rho_0 \neq \rho_1$, the translation $\rho_0 \rho_1$ has order $p$, so $s = p$; and, as in the case $I = \{1\}$, $(\rho_1 \rho_2)^2 = \rho_1 (\rho_2 \rho_1 \rho_2)$ is a non-trivial translation and $t = 2p$. If $\dim W = 1$, then $|\Gamma(\mathcal{R})| = 4p = |\ip{\rho_1, \rho_2}|$, so $\mathcal{R}$ has a single vertex, which is impossible. Hence $\dim W = 2$, which requires $l \geq 2$. The affine bijection of $W$ onto $V$ mapping $w_0, w_1, w_2$ to $0, 2e_1, 2e_2$ induces, by \cref{lem:agl}(d) (whose proof applies verbatim to $V$), an isomorphism $\psi$ of $\Gamma$ onto $D(V)$, mapping the distinguished generators $\rho_0 = \alpha_{202}$, $\rho_1$, and $\alpha_{212} = \rho_2 \rho_1 \rho_2$ of $\Gamma$ (with $j = 2$) to those of $D(V)$ acting on $\mathcal{R}_p$ in class $2_{01}$. By \cref{lem:rigidity}(a), $\mathcal{R} \cong \mathcal{R}_p$. The case $I = \{1, 2\}$ follows by duality.

		\smallskip
		(c) For (i) and (ii), this is \cref{thm:big3}(a) and \cref{thm:big1}(b), with $\Gamma = \Gamma_a$. For (iii), if $l \geq 2$, then $D(V)$ is isomorphic to $D(W)$ for any $2$-dimensional $\F_p$-subspace $W$ of $\F_q$, which is a subgroup of $\AGL(1, q)$ (\cref{lem:agl}(d)); it has index $2$ in $\Lambda_p$, contains $\rho_0$ and $\rho_1$, and doesn't contain $\rho_2$, since its elements have linear part $\pm \mathrm{Id}$.
	\end{proof}

	For $p = 3$, $\mathcal{R}_3$ is the torus map $\{3, 6\}_{(1, 1)}$, with $3$ vertices, $9$ edges, and $6$ triangles, and $\mathcal{R}_3^\delta$ is the embedding $\{6, 3\}_{(1, 1)}$ of $K_{3, 3}$ in the torus. For every $p$, $\mathcal{R}_p^\delta$ is an orientably regular embedding of $K_{p, p}$ of type $\{2p, p\}$ and genus $(p - 1)(p - 2)/2$; for the regular embeddings of complete bipartite graphs, see \cite{jones2010bipartite}.

	\Cref{thm:big2,thm:big4} determine when the full affine group occurs; by contrast, $\AGL(1, q)$ is the group of a chiral polyhedron for every $q \neq 3$ \cite{angelone2026chiral}.

	\begin{corollary}
		\label{cor:fullgroup}
		Let $q \neq 3$ be an odd prime power. Then $\AGL(1, q)$ is the automorphism group of a two-orbit polyhedron in class $2_0$ \textup{(}equivalently, in class $2_2$\textup{)} if and only if $q$ is not a prime or $q \equiv 3 \pmod 4$. It is never the automorphism group of a two-orbit polyhedron in any of the classes $2_1$, $2_{01}$, $2_{02}$, or $2_{12}$.
	\end{corollary}
	\begin{proof}
		Sufficiency is \cref{thm:big2}(a),(c). Conversely, by \cref{thm:big4}(c), a two-orbit polyhedron in $2_0$ with group $\AGL(1, q)$ is isomorphic to some $\mathcal{Q}_0(a, b, c)$ with $\Gamma = \AGL(1, q)$ satisfying \eqref{ast}. By \cref{lem:normal form}(c), either $n = q - 1$, in which case \eqref{ast} requires $a \notin \F_p$, and hence $q \neq p$, or $q \equiv 3 \pmod 4$. The last statement is \cref{thm:big4}(a).
	\end{proof}

	For a prime field, $d = 1$ for every $a$, so the polyhedra $\mathcal{P}(a, b, c)$ are always chiral by \cref{thm:big3}, and \eqref{ast} only asks that $n$ be odd. Combined with \cref{thm:big4}, this gives a complete list for $\AGL(1, p)$.

	\begin{corollary}
		\label{cor:prime}
		Let $p \geq 5$ be a prime, and let $q = p$. Two-orbit polyhedra in class $2_0$ \textup{(}or $2_2$\textup{)} with automorphism group isomorphic to a subgroup of $\AGL(1, p)$ exist if and only if $p$ is not a Fermat prime. They are precisely the polyhedra $\mathcal{Q}_0$ \textup{(}or $\mathcal{Q}_2$\textup{)} of type $\{2p, n\}$ \textup{(}or $\{n, 2p\}$\textup{)}, where $n \geq 3$ is an odd divisor of $p - 1$. Their automorphism group is $C_p \rtimes C_{2n}$, and they are orientable of genus $(n - 2)(p - 1)/2$.
	\end{corollary}
	\begin{proof}
		Here, \eqref{ast} means that $n$ is odd, and $d = 1$, so by \cref{thm:big3} the polyhedra are always two-orbit. An odd divisor $n \geq 3$ of $p - 1$ exists if and only if $p - 1$ isn't a power of $2$, that is, if and only if $p$ is not a Fermat prime. The group is $\F_p \rtimes \ip{-1, a} \cong C_p \rtimes C_{2n}$ by \cref{lem:normal form}(b), as $\ip{-1, a}$ is cyclic of order $2n$ for $n$ odd. The genus follows from \cref{thm:big1}(g) with $d = 1$. Exhaustiveness is \cref{thm:big4}(c).
	\end{proof}

	\begin{remark}
		\label{rem:james}
		W note the importance of the restriction to (at most) two flag orbits. For $q = p^l \equiv 3 \pmod 4$ with $q \geq 7$, the orientable edge-transitive embeddings of $K_q$ found by James \cite{james1990edgesymmetric} have automorphism group $\{x \mapsto ax + b \mid \text{$a$ a non-zero square}\}$, of index $2$ in $\AGL(1, q)$, and four flag orbits; they lie in the Graver\textendash Watkins class $5^*$ \cite[Section 5]{jones2021complete}.
	\end{remark}

\section{Higher ranks} 
	\label{sec:rank_at_least_4}
	\noindent Throughout this section, polytopes of rank $d$ and two-orbit actions on them are as in \cref{sub:polyhedra_maniplexes_and_flags,sub:two_orbit_polyhedra}; in particular, their sections of rank $2$ may be digons. The proof of \cref{thm:higher} doesn't use the classification in rank $3$. Instead, it uses that $\AGL(1, q)$ has no two distinct commuting involutions (\cref{lem:agl}(b)), together with \cref{lem:pointstab} and the following lemma, which rules out a certain configuration of ranks inside and outside $I$.

	\begin{lemma}
		\label{lem:triple}
		Let $\Gamma \leq \AGL(1, q)$ act freely, with two flag orbits and in class $2_I$, on a polytope $\mathcal{P}$ of rank $d$, with base flag $\Phi$. Then there are no ranks $i \in I$ and $j, k \notin I$ with $|i - k| \geq 2$ and $|j - k| \geq 2$.
	\end{lemma}
	\begin{proof}
		Suppose there are. Then $\rho_i$ and $\alpha_{kj}$ are involutions (\cref{sub:two_orbit_polyhedra}), say $\rho_i = i_x$ and $\alpha_{kj} = i_y$ (\cref{lem:agl}(b)). Since $u_k$ commutes with $u_i$ and $u_j$, we have $u_j u_i u_j = (u_j u_k) \, u_i \, (u_k u_j)$, so by \eqref{eq:reverse}, $\alpha_{jij} = \alpha_{kj} \, \rho_i \, \alpha_{jk} = i_y i_x i_y$, as $\alpha_{jk} = \alpha_{kj}^{-1} = \alpha_{kj}$. Hence $\alpha_{jij} \, \rho_i = (i_y i_x)^2 = t_{2(y - x)}$, and its $\frac{p + 1}{2}$-th power is $t_{y - x} = i_y i_x$. So $\alpha_{kj} = i_y = (i_y i_x) \, i_x$ lies in $\ip{\rho_i, \alpha_{jij}}$. Both generators of this group fix $\Phi_k$, since they map $\Phi$ to $\Phi^i$ and to $\Phi^{jij}$, and $i, j \neq k$; so $\alpha_{kj}$ fixes $\Phi_k$. But $\Phi \alpha_{kj} = \Phi^{kj} = (\Phi^k)^j$ has the same $k$-face as $\Phi^k$, as $j \neq k$, and this face isn't $\Phi_k$. This is a contradiction, so we're done.
	\end{proof}

	\begin{theorem}
		\label{thm:higher}
		Let $q$ be an odd prime power, and let $\mathcal{P}$ be a polytope of rank $d \geq 4$ \textup{(}whose sections of rank $2$ may be digons\textup{)}. Suppose that a subgroup $\Gamma \leq \AGL(1, q)$ acts freely on $\mathcal{P}$ with at most two flag orbits. Then $d = 4$, $q$ is not prime, $\mathcal{P} \cong \{p, 2, p\}$, and $\Gamma$ is its rotation subgroup, $\Gamma \cong \F_p^2 \rtimes C_2$, acting in class $2_\emptyset$.
	\end{theorem}
	It should be noted that the author's original statement did not allow for the parenthetical bit in the theorem\textemdash an AI agent found a shorter proof of that stronger statement.
	\begin{proof}
		Fix a base flag $\Phi$. If $i, k$ are ranks with $|i - k| \geq 2$, then two elements of $\Gamma$ mapping $\Phi$ to $\Phi^i$ and to $\Phi^k$ would be distinct commuting involutions (as $\Phi^{ik} = \Phi^{ki}$), contradicting \cref{lem:agl}(b). With $(i, k) = (0, 2)$, this shows that $\Gamma$ isn't transitive on flags, so $\Gamma$ acts in a class $2_I$; and, applied to $\rho_i$ and $\rho_k$, it shows that $I$ contains no two ranks $i, k$ with $|i - k| \geq 2$. Hence $J \defeq I \cap \{0, 1, 2, 3\}$ is one of $\emptyset$, $\{0\}$, $\{1\}$, $\{2\}$, $\{3\}$, $\{0, 1\}$, $\{1, 2\}$, and $\{2, 3\}$. \Cref{lem:triple}, with $(i, j, k) = (0, 1, 3)$, $(1, 0, 3)$, $(2, 3, 0)$, $(3, 2, 0)$, and $(2, 3, 0)$, excludes $J = \{0\}$, $\{1\}$, $\{2\}$, $\{3\}$, and $\{1, 2\}$, respectively.

		\smallskip
		\emph{(The cases $J = \{0, 1\}$ and $J = \{2, 3\}$.)} Let $J = \{0, 1\}$. Since $u_0$ commutes with $u_2$ and $u_3$, \eqref{eq:reverse} gives $\rho_0 \, \alpha_{23} = \alpha_{230} = \alpha_{023} = \alpha_{23} \, \rho_0$. Here $\alpha_{23} \neq 1$, as $\Phi^{23} \neq \Phi$, and $\alpha_{23}$ isn't a translation, since a non-trivial translation commutes with no involution. So $\alpha_{23}$ has a unique fixed point $v$, and $\rho_0$ fixes $v$ (see the remark after \cref{lem:agl}); hence $\rho_0 = i_{2v}$ by \cref{lem:agl}(b). The stabilizer of the base vertex $\Phi_0$ contains $\alpha_{23}$ and the involution $\rho_1$, as $\Phi^{23}$ and $\Phi^1$ contain $\Phi_0$, so it contains $i_{2v} = \rho_0$ by \cref{lem:pointstab}. But $\Phi \rho_0 = \Phi^0$ doesn't contain $\Phi_0$. This is a contradiction. The case $J = \{2, 3\}$ is the same, with the ranks $0, 1, 2, 3$ replaced by $3, 2, 1, 0$: now $\rho_3$ commutes with $\alpha_{10}$, and the stabilizer of $\Phi_3$ contains $\alpha_{10}$ and $\rho_2$.

		\smallskip
		\emph{(The case $J = \emptyset$.)} Let $\sigma_1 \defeq \alpha_{10}$, $\sigma_2 \defeq \alpha_{21}$, and $\sigma_3 \defeq \alpha_{32}$. By \eqref{eq:reverse}, $\alpha_{20} = \sigma_1 \sigma_2$, $\alpha_{31} = \sigma_2 \sigma_3$, and $\alpha_{30} = \sigma_1 \sigma_2 \sigma_3$ (\eg, $u_3 u_0 = u_3 u_2 \cdot u_2 u_1 \cdot u_1 u_0$), and these are involutions, so they have linear part $-1$ (\cref{lem:agl}(b)). Comparing linear parts, $\lambda(\sigma_1) = \lambda(\sigma_3) = 1$ and $\lambda(\sigma_2) = -1$; that is, $\sigma_1$ and $\sigma_3$ are translations, and $\sigma_2$ is an involution. This is the argument of \cite[Theorem 4.5(b)]{angelone2026chiral}.

		\smallskip
		\emph{(Rank $d \geq 5$.)} If $d \geq 5$, then the arguments above apply equally to the ranks $1, 2, 3, 4$ in place of $0, 1, 2, 3$, and show that $I \cap \{1, 2, 3, 4\} = \emptyset$ and that $\alpha_{32} = \sigma_3$ is an involution. But $\sigma_3$ is a translation. This is a contradiction, so $d = 4$ and $I = \emptyset$, and $\Gamma = \ip{\sigma_1, \sigma_2, \sigma_3}$, as it is generated by $\alpha_{10} = \sigma_1$, $\alpha_{20} = \sigma_1 \sigma_2$, and $\alpha_{30} = \sigma_1 \sigma_2 \sigma_3$ (\cref{sub:two_orbit_polyhedra}, with $j = 0$).

		\medskip
		We now identify $\mathcal{P}$ with the regular $4$-polytope $\{p, 2, p\}$. Write $\sigma_1 = t_x$, $\sigma_3 = t_y$, and $\sigma_2 = i_c$; here $x, y \neq 0$, as $\Phi^{10}, \Phi^{32} \neq \Phi$. An element of $\ip{\sigma_1} \cap \ip{\sigma_3}$ fixes $\Phi_2, \Phi_3$ (as $\sigma_1$ does) and $\Phi_0, \Phi_1$ (as $\sigma_3$ does), hence fixes $\Phi$, so it is trivial. Thus $x, y$ are linearly independent over $\F_p$, so $q$ is not prime, and $\Gamma = \ip{i_c, t_x i_c, t_y i_c} = D(W)$ by \cref{lem:agl}(d), where $W$ is the affine plane through $c$ with direction $\F_p x + \F_p y$. So $\Gamma \cong \F_p^2 \rtimes C_2$, where $\sigma_1, \sigma_3$ generate the translations and $\sigma_2$ inverts both. On the other hand, the regular polytope $\{p, 2, p\}$ is directly regular, and its rotation subgroup acts on it in class $2_\emptyset$, with $\sigma_1' = \rho_0 \rho_1$, $\sigma_2' = \rho_1 \rho_2$, and $\sigma_3' = \rho_2 \rho_3$ by \eqref{eq:aut}. Here $\sigma_1'$ and $\sigma_3'$ have order $p$ and generate the translations $C_p \times C_p$ of $\F_p^2 \rtimes C_2$ (\cref{rem:degenerate}), and $\sigma_2'$ is an involution inverting both, as $\rho_1 \rho_2 = \rho_2 \rho_1$. Hence there is an isomorphism $\psi$ of $\Gamma$ onto this rotation subgroup with $\psi(\sigma_m) = \sigma_m'$ for $m = 1, 2, 3$. It maps $\alpha_{02} = \sigma_1 \sigma_2$, $\alpha_{12} = \sigma_2^{-1}$, and $\alpha_{32} = \sigma_3$ to the corresponding elements for $\{p, 2, p\}$, so \cref{lem:rigidity}(a), with $j = 2$, gives an isomorphism $\Psi$ of $\mathcal{P}$ onto $\{p, 2, p\}$ with $\Psi(\Lambda \gamma) = \Psi(\Lambda) \, \psi(\gamma)$; under $\Psi$, $\Gamma$ is the rotation subgroup.
	\end{proof}

	\clearpage
	\begin{corollary}
		\label{cor:higher}
		Let $q$ be an odd prime power, and let $\mathcal{P}$ be a polytope of rank $d \geq 4$.
		\begin{enumerate}
			\item If $\mathcal{P}$ is a two-orbit polytope, in any of the $2^d - 1$ classes, then $\Gamma(\mathcal{P})$ is not isomorphic to a subgroup of $\AGL(1, q)$.
			\item If $\mathcal{P}$ is regular and $\Gamma(\mathcal{P})$ has a subgroup of index at most $2$ isomorphic to a subgroup of $\AGL(1, q)$, then $q$ is not prime and $\mathcal{P} \cong \{p, 2, p\}$.
		\end{enumerate}
	\end{corollary}

	\begin{remark}
		\label{rem:degenerate}
		The regular polytope $\{p, 2, p\}$, whose sections $\Phi_3/\Phi_0$ are digons, has automorphism group $D_p \times D_p$. Its rotation subgroup, consisting of the pairs $(x, y)$ in which $x$ and $y$ are both rotations or both reflections, is isomorphic to $D(V) = \{x \mapsto \pm x + v \mid v \in \F_p^2\}$, hence to a subgroup of $\AGL(1, q)$ whenever $q$ is not prime (\cref{lem:agl}(d)). So the exception in \cref{thm:higher} and \cref{cor:higher}(b) occurs for every $q$ that is not prime; in the proof of \cref{thm:higher}, it is the case $J = \emptyset$, where the element $\sigma_2$ is an involution.
	\end{remark}

	\begin{problem}
		Determine the regular and two-orbit polyhedra whose automorphism groups are subgroups of $\AGAL(1, q)$. By \cref{thm:big3}(c), the regular polyhedra $\mathcal{P}(a)$, $\mathcal{Q}_0(a)$, and $\mathcal{Q}_2(a)$ with $a^{-1} = a^{p^k}$ for some $k$ are examples, with automorphism group $\Gamma_a \rtimes \ip{x \mapsto x^{p^{d/2}}} \leq \AGAL(1, \F_p(a))$.
	\end{problem}

\bookmarksetupnext{level=section}
\subsection*{Acknowledgement} 
	The author thanks Egon Schulte for the collaboration on \cite{angelone2026chiral}, on which this paper builds, and for extremely helpful advice and encouragement.

\bookmarksetupnext{level=section}
\subsection*{AI disclosure statement} 
	Generative AI (specifically, Anthropic's \texttt{Claude}) was used in the production of this article in the following ways: the author interfaced with \texttt{Claude} to assist in writing GAP \cite{gap2024,ramp2022} code and testing against conjectures. The AI model also assisted in gathering citations and cross-referencing the author's results against literature the author might not have previously seen. In particular, the insights of \cref{rem:maps} were uncovered with the help of \texttt{Claude}. On the theory side, the AI model helped, in previous drafts, to phrase newly-condensed lemmas and consolidate their proofs (\cf \cref{lem:agl,lem:galois}), and, in the case of \cref{lem:galois,thm:higher} of the current draft, provided simpler proofs. All other statements and proofs were originallly written by the author.

\bibliographystyle{amsplain}
\bibliography{main_v5}
\end{document}